\documentclass[10pt]{article}
\usepackage{dcolumn}
\usepackage{bm}
\usepackage{hyperref}
\usepackage{verbatim}       

\usepackage{color}
\usepackage{graphicx}
\usepackage{array}

\usepackage{amsthm}
\usepackage{amssymb}

\usepackage{amstext}
\usepackage{psfrag}
\usepackage{amsmath}
\usepackage{amsfonts}
\usepackage{units}
\usepackage{mathrsfs}

\newtheorem{theorem}{Theorem}[section]
\newtheorem{corollary}[theorem]{Corollary}
\newtheorem{lemma}[theorem]{Lemma}
\newtheorem{conjecture}{Conjecture}
\newtheorem{proposition}[theorem]{Proposition}
\newtheorem*{theorem*}{Theorem}
\newtheorem{definition}[theorem]{Definition}
\theoremstyle{remark}
\newtheorem{remark}[theorem]{Remark}

\newtheorem*{claim*}{Claim}  

\usepackage{enumitem}

\newcommand{\R}{\mathbb{R}}
\newcommand{\N}{\mathbb{N}}
\newcommand{\Ric}{\mathrm{Ric}}
\newcommand{\vol}{\operatorname{vol}}
\newcommand{\Mid}{\operatorname{Mid}}
\newcommand{\Jac}{\operatorname{Jac}}
\newcommand{\tr}{\operatorname{tr}}

\newcommand{\Lg}{\mathcal{L}}
\newcommand{\tM}{\widetilde M}
\newcommand{\tg}{\widetilde g}
\makeatletter
\renewcommand\paragraph{\@startsection{paragraph}{4}{\z@}{3.25ex \@plus1ex \@minus.2ex}{-1em}{\normalfont\normalsize\itshape}}
\makeatother

\begin{document}

\title{\Large Proof of Bartnik's cosmological splitting conjecture}

\author{E. Minguzzi\footnote{Dipartimento di Matematica, Universit\`a degli Studi di Pisa,  Via
B. Pontecorvo 5,  I-56127 Pisa, Italy. E-mail:
ettore.minguzzi@unipi.it, ORCID:0000-0002-8293-3802}
\and A. Ohanyan\footnote{Department of Mathematics, University of Toronto, Toronto, 45 St. George Street, M5S 2E5 Toronto, Ontario, Canada. E-mail: argam.ohanyan@utoronto.ca, ORCID:0000-0002-6585-8361}
\and K. Takahashi\footnote{Mathematical Application Research Team, Division of Applied Mathematical Science, RIKEN Center for Interdisciplinary Theoretical and Mathematical Sciences (iTHEMS), 2-1 Hirosawa, Wako, Saitama 351-0198, Japan; Department of Mathematics, Institute of Science Tokyo, O-okayama, Meguro, Tokyo 152-8551, Japan. E-mail: keita.takahashi@riken.jp, ORCID:0009-0000-5162-7979}}

\date{}
\maketitle

\begin{abstract}
\noindent We prove Bartnik's conjecture: a globally hyperbolic spacetime with compact Cauchy hypersurfaces, which is timelike geodesically complete and satisfies the timelike convergence condition, splits isometrically as a product of a line with a compact Riemannian manifold. The methods are based on the theory of Cauchy Busemann functions and on the study of the cosmological horizon which a counterexample would contain. The lack of null geodesic completeness among the assumptions is overcome by working in the product of the spacetime with a spacelike line, whose non-horizontal null geodesics project to timelike geodesics of the spacetime. These methods lead to further results for globally hyperbolic spacetimes. Assuming only a lower bound on the timelike Ricci curvature, we prove a variant of Galloway's null splitting theorem, in which null completeness is replaced by timelike completeness, and a version of Penrose's singularity theorem, which concludes timelike, besides null, geodesic incompleteness. Under the timelike convergence condition, we also obtain a version of the Hawking--Penrose theorem in which no genericity condition is assumed and the incomplete geodesic is timelike, the only exceptions being the products above.


\end{abstract}

\newpage
\tableofcontents

\section{Introduction}
\label{section: introduction}

\subsection{Background}
\label{subsection: background}

The singularity theorems of Penrose and Hawking \cite{penrose1965gravitational,hawking1967occurrence,HawkingPenrose} show that causal geodesic incompleteness arises under remarkably general conditions. In the cosmological setting, namely for globally hyperbolic spacetimes with compact Cauchy hypersurfaces, the Hawking--Penrose theorem \cite{HawkingPenrose} implies causal geodesic incompleteness under the timelike convergence condition and the causal genericity condition. The latter assumption cannot simply be dropped. Indeed, the product spacetimes $(\R\times S,-dt^2+h)$, with $(S,h)$ a compact Riemannian manifold of non-negative Ricci curvature, satisfy all the remaining hypotheses and are geodesically complete. Bartnik conjectured that these products are the only timelike geodesically complete examples \cite[Conj.~2]{Bartnik1988remarks}.

By the Lorentzian splitting theorem \cite{eschenburg1988splitting,galloway1989lorentzian,newman1990proof,Quintetsmooth}, it suffices to establish the existence of a timelike line. The compactness of the Cauchy hypersurfaces makes it straightforward to construct a causal line by taking a limit of maximizing timelike geodesic segments extending increasingly far into the past and the future \cite[p.~298]{EhrlichGalloway}. The difficulty is that the limit may be null. Indeed, Ehrlich and Galloway \cite[Thm.~2]{EhrlichGalloway} constructed a causally geodesically complete spacetime with compact Cauchy hypersurfaces which admits null lines but no timelike lines. Their example violates the timelike convergence condition, showing that causal geodesic completeness and spatial compactness alone do not suffice.

Another approach goes back to Bartnik himself, who showed that, under the assumptions of the conjecture, the existence of a constant mean curvature (CMC) Cauchy hypersurface implies the splitting \cite{Bartnik1988remarks}. However, if timelike geodesic completeness is dropped, such hypersurfaces need not exist \cite{Bartnik1988remarks,LingOhanyanExamples}, even in vacuum \cite{ChruscielGallowayPollack,OhanyanLingVacuum}.

Several partial results were obtained along these two lines. Under the stronger assumption of non-positive timelike sectional curvature, the existence of a timelike line can be established \cite[Cor.~4]{EhrlichGalloway}, and the corresponding splitting result, which covers spacetime dimension two, predates the publication of Bartnik's conjecture \cite[Thm.~5.5]{BEMG1985} (see also \cite{EhrlichGalloway,FloresHerreraSolisBartnik}). On the other hand, Galloway and Ling \cite{GallowayLingExpandingCMC} established the existence of a CMC Cauchy hypersurface under the additional assumption that some smooth spacelike Cauchy hypersurface has non-negative mean curvature. Other approaches to the conjecture include \cite{GallowayVegaAchronal,GallowayVegaHausdorff,GMO,OhanyanPharmonic,GLO,MinguzziWall,Takahashi}.

We do not attempt a comprehensive survey. For further details, we refer the reader to Galloway's survey \cite{Gallowaysurvey}, to the introductions of \cite{MinguzziWall,OhanyanPharmonic}, and to the references therein.

In this work we establish Bartnik's conjecture in full generality.

\begin{quote}\small
\textit{Note added.} After the first version of this work appeared (arXiv:\allowbreak 2612.21104v1, 13 December 2026), two alternative proofs of the conjecture were announced, two and three days later, respectively. The former, by Akdemir \cite{Akdemir} (arXiv:2612.23930v1, 15 December 2026), is based on a form of Jang's equation, obtained by restricting the wave operator to functions with unit timelike gradient. It obtains the timelike line by means of the Cauchy Busemann functions introduced by the first author in \cite{MinguzziWall} (first version, arXiv:2610.17092v1, 12 October 2026) and of some of their properties \cite[Thms.~6.9 and 7.3]{MinguzziWall}, while its comparison with the distance from remote points has a close precedent in \cite[Lem.~8.1 and Thm.~8.2]{MinguzziVA}. The latter, by Guo, Wang and Liu \cite{GuoWangLiu} (arXiv:2612.26184v1, 16 December 2026), compares the Busemann function of a timelike ray with normalized distances from points receding to the past, and relies on a center manifold reduction. It uses the product trick of \cite{MinguzziWall}, and its construction of the timelike line and its analysis of the early horizon have points of contact with \cite[Thms.~7.2 and 8.2]{MinguzziWall}. These proofs have their own merits, as they bring different techniques to the problem. Still, it seems to us that the proof presented here remains the simplest, since it requires neither the regularization of a quasilinear elliptic equation nor a center manifold reduction. Moreover, it has the advantage of leading to some further results, on null splitting and on singularity theorems, which we outline in Section~\ref{subsection: main result discussion}.
\end{quote}

\subsection{Main results}
\label{subsection: main result discussion}

We state here the three main results of this work. They are numbered in the sections where they are proved. The first one is the conjecture itself (Theorem~\ref{thm:main}).

\begin{theorem*}[Bartnik's cosmological splitting conjecture]
Let $(M,g)$ be a smooth, connected, time-oriented, globally hyperbolic spacetime of dimension $n+1$, $n\ge1$, with a compact Cauchy hypersurface. Suppose all timelike geodesics are complete in both time directions and
\[
\Ric(v,v)\ge0\quad\text{for every timelike vector } v.
\]
Then $(M,g)$ is isometric to $(\R\times S,-dt^2+h)$ for a compact connected Riemannian manifold $(S,h)$ with $\Ric_h\ge0$.
\end{theorem*}

The curvature assumption is the timelike convergence condition (TCC). The other two results do not need it in full. They hold if the timelike Ricci curvature is bounded from below, namely if there is a constant $\beta\ge0$ such that
\begin{equation}\label{eq:R}
\Ric(v,v)\ge \beta\,g(v,v)\quad\text{for every timelike vector } v. \tag{R}
\end{equation}
For unit timelike vectors this reads $\Ric(v,v)\ge-\beta$. The TCC is the case $\beta=0$. By continuity \eqref{eq:R} implies the null convergence condition (NCC), that is, $\Ric(k,k)\ge0$ for every null vector $k$. Thus \eqref{eq:R} is an intermediate condition between the TCC and the NCC. In contrast with the TCC, it accommodates vacuum spacetimes with a positive cosmological constant, such as de Sitter spacetime.

The second result is an analogue of Galloway's null splitting theorem \cite{Galloway00}, in which null completeness is replaced by timelike completeness (Theorem~\ref{thm:localsplit}).

\begin{theorem*}[Null splitting under timelike completeness]
Let $(M,g)$ be a globally hyperbolic, timelike geodesically complete spacetime of dimension $n+1$, $n\ge2$, satisfying \eqref{eq:R}. Let $\lambda$ be a null line in $M$. Then the connected components of $\partial I^-(\lambda)$ and $\partial I^+(\lambda)$ containing $\lambda$ coincide, and form a smooth, closed, achronal, totally geodesic null hypersurface.
\end{theorem*}

The third result is a variant of Penrose's singularity theorem \cite{penrose1965gravitational}, in which the incomplete geodesics are timelike, and not just null (Theorem~\ref{thm:penrose}). Earlier timelike versions of Penrose's singularity
theorem were obtained by Garc\'ia-Heveling
\cite{GarciaHeveling2024Radial} and by Burgos,
Garc\'ia-Heveling and Graf
\cite{BurgosGarciaHevelingGraf2026}
under the TCC and additional integral conditions
on radial tidal forces.

\begin{theorem*}[Timelike Penrose theorem]
Let $(M,g)$ be a globally hyperbolic spacetime of dimension $n+1$, $n\ge2$, satisfying \eqref{eq:R} and admitting a non-compact Cauchy hypersurface. Suppose that $M$ contains a future trapped surface, namely a non-empty smooth compact spacelike submanifold $S$ of codimension two without boundary, whose two future null expansions are negative. Then $(M,g)$ is future timelike geodesically incomplete, besides being future null geodesically incomplete.
\end{theorem*}

In fact we obtain more precise information. The set $J^+(S)\setminus I^+(S)$ contains a future-inextendible null geodesic starting from $S$, every such geodesic is incomplete, and near each of its points there are future-inextendible maximizing timelike geodesics whose total proper time is as small as desired. Physically, there are freely falling observers, outside the causal future of the trapped surface, with an arbitrarily short remaining life. The classical theorem gives only the incomplete null geodesic, though under the weaker NCC. Whether the NCC suffices for the timelike conclusion is a question which we discuss in Section~\ref{sec:conclusions}.

\paragraph{Ingredients of the proof.} The proof of Bartnik's splitting conjecture combines several ingredients from the literature. The theory of Cauchy Busemann functions of \cite{MinguzziWall} shows that a counterexample would have disjoint future and past cosmological developments, and hence a non-empty future cosmological horizon, which is the object we study. The analysis of the horizon near null lines follows Galloway's approach to null splitting through maximum principles for null hypersurfaces \cite{Galloway00}, combined with the semiconvexity of horizons \cite{CDGH01,Minguzzi15} and with the cylinder approach to $C^0$ null hypersurfaces developed for the area theorem in \cite{Minguzzi15}. The deformation of the marginal cuts rests on the stability theory of marginally outer trapped surfaces of Andersson, Mars and Simon \cite{AMS08} and, in the degenerate case, on the constant-expansion foliation argument presented by Galloway and Ling in their work on the rigidity of Penrose's singularity theorem \cite{GallowayLingPenrose}. These tools also enter the three-dimensional rigidity results of \cite{GLO}.

The product $M\times\R$ of the spacetime with a spacelike line (product trick, see \cite[Sect.~5.2]{MinguzziCausality}) is used twice. The first time it serves to obtain a focusing theorem which does not assume null completeness (Theorem~\ref{thm:focus}). There we deform a trapped patch in the product, and we use the fact that null geodesics of $M\times\R$ with a vertical component project to timelike geodesics of $M$. The second time it gives the final contradiction. There we use the calibrated rays of the Cauchy Busemann functions, lifted to null geodesics of $M\times\R$ as in \cite{MinguzziVA}, in an argument which follows the pattern of Hawking's proof of the area theorem \cite{HawkingEllis,CDGH01}. The results of \cite{MinguzziWall,MinguzziVA} are stated with version-specific references where they enter. The proof is in spacetime dimension at least three until the last paragraph, which recalls the known two-dimensional case.

In the first arXiv version of this work the focusing theorem was obtained by a different argument, based on the volume of the sets of timelike midpoints, which is an instance of the timelike measure contraction property \cite{CavallettiMondino,BraunRenyi}. That proof is independent of the one given here, and its two volume estimates may be useful in other contexts. For this reason we have kept it in Appendix~\ref{app:volume}.

\paragraph{Other results.} Some intermediate results may be of independent interest: the focusing theorem already mentioned (Theorem~\ref{thm:focus}); the estimate behind it, which bounds the time separation from a trapped patch to its null front (Lemma~\ref{lem:frontbound}); a null maximum principle in which the expansion inequalities are required only at points of second differentiability (Theorem~\ref{thm:mp}); and a one-sided version of the timelike Penrose theorem, for regions whose boundary is trapped in just one direction (Corollary~\ref{cor:penrose-one-side}).

Read in the contrapositive, the splitting theorem gives a version of the Hawking--Penrose theorem for cosmological spacetimes in which no genericity condition is assumed.

\begin{corollary}[Singularities in cosmological spacetimes]\label{cor:HP}
Let $(M,g)$ be a globally hyperbolic spacetime with compact Cauchy hypersurfaces satisfying the timelike convergence condition. Then either $(M,g)$ is timelike geodesically incomplete, or it is isometric to $(\R\times S,-dt^2+h)$ for a compact Riemannian manifold $(S,h)$ with $\Ric_h\ge0$. In particular, $(M,g)$ is timelike geodesically incomplete if at some point $\Ric(v,v)>0$ for every timelike vector $v$.
\end{corollary}

The last statement holds because $\partial_t$ is parallel in the products, so that $\Ric(\partial_t,\partial_t)=0$. In the case of closed universes, the Hawking--Penrose theorem \cite{HawkingPenrose} assumes chronology, the timelike convergence condition, a compact achronal edgeless set and the generic condition, and concludes that some causal geodesic is incomplete. The generic condition cannot simply be dropped, since the products are causally geodesically complete, and it fails in them along the integral curves of $\partial_t$, as $R(\cdot,\partial_t,\partial_t,\cdot)=0$. Corollary~\ref{cor:HP} shows that, under global hyperbolicity, this is the only obstruction, and it gives an incomplete timelike, rather than causal, geodesic, namely an observer of finite proper time, though in an unspecified time direction. The direction is fixed if some Cauchy hypersurface has expansion bounded below by a positive constant, since then every past-directed timelike geodesic is incomplete by Hawking's theorem \cite[Sect.~8.2]{HawkingEllis}. Corollary~\ref{cor:HP} needs no information on the expansion, but it does not tell the direction.

\begin{remark}[Incomplete timelike rays]\label{rem:rays}
Our proof shows that in the splitting theorem the assumption of timelike geodesic completeness can be weakened to the completeness of the future and past timelike rays, namely of the inextendible timelike geodesics with one endpoint which maximize the Lorentzian length between any two of their points. Thus, under the assumptions of Corollary~\ref{cor:HP}, either $(M,g)$ is isometric to one of the products, or it contains an incomplete timelike ray, that is, an observer of finite proper time, in the future or in the past, whose worldline is maximizing. This fact was first noted by C.~Lange \cite{Langeraycompleteness} after the first version of this work appeared, by adapting the proof of that version to finite compactness, which is equivalent to timelike ray completeness by \cite{HeidenreichLange}.

In our proof completeness is used only through rays. In Section~\ref{sec:CB} it is needed just for the timelike rays which maximize the distance from a compact Cauchy hypersurface \cite[Rem.~2.5]{MinguzziWall}, and then the calibrated rays, which are the only ones used in Section~\ref{sec:bend}, are automatically complete \cite[Thm.~5.12(i)]{MinguzziWall}. In Sections~\ref{sec:focus}--\ref{sec:deform} it is used through Proposition~\ref{prop:shortrays}, where the incomplete geodesics are timelike rays. The timelike line found at the end is complete, and in the globally hyperbolic case the splitting theorem does not need further completeness assumptions \cite{galloway1989lorentzian}. Finally, spacetime dimension two is reduced to dimension three by taking the product with a flat circle, since the timelike rays and lines of this product project to timelike rays and lines of $M$, with proportional proper time. By Theorem~\ref{thm:penrose} and Lemma~\ref{lem:cone}, the incomplete timelike geodesic can be chosen to be a ray also in Theorem~\ref{thm:HP}.
\end{remark}

The compactness of the Cauchy hypersurfaces is essential in Corollary~\ref{cor:HP}, even in vacuum. The solutions constructed by Christodoulou and Klainerman in their proof of the stability of Minkowski spacetime \cite{ChristodoulouKlainerman} are vacuum spacetimes of dimension four, with Cauchy hypersurfaces diffeomorphic to $\R^3$, which are causally, and hence timelike, geodesically complete, and they are not flat in general. They are not products, for the spatial factor of a vacuum product is Ricci flat, hence flat in dimension three.

By joining Corollary~\ref{cor:HP}, for compact Cauchy hypersurfaces, with the timelike Penrose theorem, for non-compact ones, we obtain a timelike version of the Hawking--Penrose theorem under each of its three classical alternatives: a compact achronal set without edge, a trapped surface, or a point whose light cone reconverges. This is Theorem~\ref{thm:HP}, to which Section~\ref{sec:HP} is devoted. We restate it here for convenience:

\begin{theorem*}[Timelike Hawking--Penrose theorem]
Let $(M,g)$ be a globally hyperbolic spacetime of dimension $n+1$, $n\ge2$, satisfying the timelike convergence condition. Suppose that at least one of the following conditions holds.
\begin{enumerate}[label=\textup{(\roman*)}]
\item $M$ contains a non-empty compact achronal set without edge.
\item $M$ contains a non-empty smooth compact spacelike submanifold $S$ of codimension two without boundary, such that $\theta_k(S)<0$ for every non-zero future null normal $k$.
\item The future light cone, or the past light cone, of some point $p$ reconverges.
\end{enumerate}
Then either $(M,g)$ is timelike geodesically incomplete, or it is isometric to $(\R\times\Sigma,-dt^2+h)$ for a compact connected Riemannian manifold $(\Sigma,h)$ with $\Ric_h\ge0$. Moreover, the second alternative is excluded in each of the following cases: if \textup{(ii)} holds; if the timelike genericity condition holds; if \textup{(iii)} holds and the fundamental group of $M$ is infinite.
\end{theorem*}

\paragraph{Consequences in general relativity.} We mention some of them. Throughout this discussion, we assume \(n\geq2\).
\begin{enumerate}[label=(\alph*)]
\item Consider a perfect fluid with energy density $\rho$, pressure $p$ and velocity $u$, and the Einstein equations with vanishing cosmological constant, in units $G=c=1$. Assume that the spacetime admits a compact Cauchy hypersurface. In spacetime dimension $4$, for every unit timelike vector $v$,
\[
\Ric(v,v)=8\pi\big[(\rho+p)\,g(u,v)^2-\tfrac12(\rho-p)\big].
\]
Since $g(u,v)^2\ge1$, with equality for $v=u$, the timelike convergence condition is equivalent to $\rho+p\ge0$ and $\rho+3p\ge0$, and under it $\Ric(v,v)\ge\Ric(u,u)=4\pi(\rho+3p)$. 
Hence, under the timelike convergence condition, \(\rho+3p>0\) at a single event implies timelike incompleteness by Corollary~\ref{cor:HP}. This is the case, in particular, if \(\rho>0\) and \(p\geq0\) at that event. Conversely, suppose that $(M,g)$ is timelike geodesically complete and that the fluid satisfies the timelike convergence condition, so that $(M,g)$ is one of the products. Then $\Ric(\partial_t,\partial_t)=0$, so $\rho+3p\le0$, and therefore $\rho+3p=0$. With $\rho=-3p$ the formula reads $\Ric(\partial_t,\partial_t)=8\pi(\rho+p)\big(g(u,\partial_t)^2-1\big)$, which vanishes only if $\rho=p=0$ or $u=\partial_t$. Thus at each event either there is no fluid, or the fluid is at rest in the product, with $p=-\rho/3\le0$.
\item In vacuum with vanishing cosmological constant, the Einstein equations give $\Ric_g=0$. In a product, $\partial_t$ is parallel, so $\Ric_g(\partial_t,\cdot)=0$ and $\Ric_g$ coincides with $\Ric_h$ on vectors tangent to $S$. Thus $(S,h)$ is Ricci flat. For $n=3$ it is flat, since in dimension three the curvature tensor is determined by the Ricci tensor. Hence a spatially compact vacuum spacetime of dimension four is either timelike geodesically incomplete or a flat static product $\R\times S$, with $S$ a compact flat three-manifold. In higher dimensions non-flat Ricci flat factors may occur.
\item In vacuum with cosmological constant $\Lambda$, the Einstein equations give $\Ric=\tfrac{2\Lambda}{n-1}\,g$, that is, $\Ric=\Lambda g$ in spacetime dimension four. If $\Lambda<0$ the timelike convergence condition is satisfied strictly, so the spacetimes of this type with compact Cauchy hypersurfaces are always timelike geodesically incomplete. If $\Lambda>0$ the timelike convergence condition fails and Corollary~\ref{cor:HP} does not apply. Indeed, de Sitter spacetime has compact Cauchy hypersurfaces and is timelike geodesically complete, but it is not a product.
\item The null splitting theorem and the timelike Penrose theorem apply also for $\Lambda>0$. Consider the equations $\Ric-\tfrac12Rg+\Lambda g=8\pi T$, where $R$ is the scalar curvature. Taking the trace one finds
\[
\Ric=8\pi\Big(T-\frac{\tr_g T}{n-1}\,g\Big)+\frac{2\Lambda}{n-1}\,g .
\]
If the matter satisfies the strong energy condition, in the sense that the first term on the right-hand side is non-negative on timelike vectors, then \eqref{eq:R} holds with $\beta=\max\{0,2\Lambda/(n-1)\}$. So, under this condition on matter, a trapped surface in a globally hyperbolic spacetime with non-compact Cauchy hypersurfaces implies that some freely falling observers have finite proper time, for any value of the cosmological constant.
\end{enumerate}

\subsection{Notation and conventions}
\label{subsection: notation conventions}

\paragraph{Causality.} We use signature $(-,+,\dots,+)$. Write $x\ll y$ if a future timelike curve runs from $x$ to $y$, and $x\le y$ if $x=y$ or a future causal curve does. For $E\subset M$ set $I^+(E)=\{y: x\ll y \text{ for some } x\in E\}$ and define $J^+(E)$ using $\le$. Reverse the relations for $I^-(E)$, $J^-(E)$. A set $P$ is a past set if $I^-(P)\subset P$, and future sets are defined dually. An achronal set has no timelike-related pair. The time separation $d(x,y)$ is the supremum of the lengths $\int\sqrt{-g(\dot\gamma,\dot\gamma)}$ of future causal curves from $x$ to $y$, with value zero if no such curve exists. A timelike line is an inextendible timelike geodesic maximizing between each pair of its points. A null line is an inextendible achronal null geodesic. A ray has the corresponding one-sided property, that is, it has a starting point and it is inextendible and maximizing, respectively achronal, in the direction indicated. Inextendibility means absence of an endpoint in spacetime. Affine completeness means existence for all affine parameters in the indicated direction. We denote by $\vol$ the volume measure of $g$, given in local coordinates by the density $\sqrt{|\det g|}$; it is a measure, not a volume form, since we do not assume orientability. Area measures on lower dimensional submanifolds will be indexed by the corresponding metric to separate the notation.

A spacetime is \emph{cosmological} if it is globally hyperbolic with compact Cauchy hypersurfaces. A Cauchy hypersurface here is acausal and meets each inextendible causal curve once. Global hyperbolicity is equivalent to the existence of such a hypersurface. We take a smooth Cauchy temporal function $\tau:M\to\R$ onto $\R$, increasing to the future, with timelike gradient and spacelike Cauchy levels. Its normal time flow identifies $M$ diffeomorphically with $\R\times\tau^{-1}(0)$, so all levels are compact and connected in the cosmological case \cite[Thm.~1.1]{BernalSanchez}. For compact $K,L$ the diamond $J^+(K)\cap J^-(L)$ is compact and the causal relation is closed. The time separation is finite, continuous, and attained for causally related points. We use the limit-curve theorem with arclength in a complete auxiliary Riemannian metric and the local Lipschitz graph theorem for achronal boundaries \cite[Thms.~2.51, 2.87(iii), Prop.~4.118, Thms.~4.123--4.124]{MinguzziCausality}. We use the push-up property $x\le y\ll z$ or $x\ll y\le z\Rightarrow x\ll z$. A causal curve which is not a null pregeodesic, in particular one with a corner between distinct null directions, has timelike-related endpoints \cite[Ch.~10, Prop.~46]{ONeill}.

Throughout, $(M,g)$ denotes a smooth, connected,
time-oriented spacetime of dimension $n+1$, $n\ge1$,
which we assume to be globally hyperbolic unless stated
otherwise. We denote the future unit normal of a smooth
spacelike hypersurface by $\nu$. We denote the Levi-Civita connection of $(M,g)$ by
$\nabla$ and that of a spacelike hypersurface $\Sigma$
with its induced Riemannian metric by $\nabla^\Sigma$.
We use the same symbols for the corresponding gradients
of functions.

\paragraph{Expansion and signs.} The timelike convergence condition (TCC), that is, $\Ric(v,v)\ge0$ for all timelike vectors $v$, implies the lower bound \eqref{eq:R}, which in turn implies the null convergence condition (NCC), that is, $\Ric(k,k)\ge0$ for all null vectors $k$, by continuity. For a spacelike codimension-two submanifold $C$, a null normal $k$, and an orthonormal tangent frame $(e_i)_{i=1}^{n-1}$, set
\[
\theta_k(C)=\sum_{i=1}^{n-1} g(\nabla_{e_i}k,e_i).
\]
Thus $\theta_{fk}=f\theta_k$. On a spacelike slice $\Sigma$ with future unit normal $\nu$, put $k_\Sigma(X,Y)=g(\nabla_X\nu,Y)$. For a unit normal $m$ of $C$ in $\Sigma$, write $H_m=\sum_i g(\nabla_{e_i}m,e_i)$. Then $\theta_{\nu+m}=\tr_{TC}k_\Sigma+H_m$. When the slice is fixed we write $k$ for $k_\Sigma$. A cut with $\theta_{\nu+m}=0$ is called marginal for that chosen side. A smooth hypersurface is null if its induced metric has a one-dimensional kernel at each point. It is totally geodesic if its tangent vector fields have tangent covariant derivatives along the hypersurface. For a null hypersurface this is equivalent to vanishing of its null second fundamental form. All normals described as inward or outward are relative to the indicated domain on the slice.

\section{Strategy of the proof}\label{sec:strategy}

We describe the structure of the argument for Bartnik's splitting conjecture. Several notions will only be defined later, so this section is not meant to be fully understandable at first reading. We suggest returning to it while reading the paper, as a guide to the role of each step.

\paragraph{Reduction.} Fix a compact spacelike Cauchy hypersurface and consider its future and past Cauchy Busemann functions $b^\pm$ \cite{MinguzziWall}, with finiteness domains $U^+=\{b^+<\infty\}$ and $U^-=\{b^->-\infty\}$ (Section~\ref{sec:CB}). If $U^+\cap U^-\ne\emptyset$, the spacetime splits (Theorem~\ref{thm:minguzzi}). We assume $U^+\cap U^-=\emptyset$ and derive a contradiction. Both developments meet every Cauchy hypersurface, so the future cosmological horizon $N^+=\partial U^+$ is non-empty; it is an achronal $C^0$ null hypersurface ruled by future-inextendible null geodesics, and a cosmological wall separates it from $N^-=\partial U^-$.

\paragraph{Focusing without null completeness (Section~\ref{sec:focus}).} Classical focusing arguments follow a null generator up to a focal point, and need null completeness to reach it. We use timelike completeness instead. Let $K$ be a compact subset of a Cauchy hypersurface whose boundary has strictly negative outward null expansion near a point $p$, and suppose that a null generator $\gamma$ starting from $p$ never enters $I^+(K)$. The idea is to show that the observers which start near $\gamma$, in its chronological past, have little proper time at their disposal before reaching $\gamma$. 

To this end we pass to the product $M\times\R$ and replace $K$ with $K\times[-a,a]$. We push this set slightly to the past near $(p,0)$, keeping the ends $z=\pm a$ fixed, and we ask whether the deformed set can reach a point at height $2a$ above the original front. At the first contact there would be a null segment, normal to the deformed set, which climbs a height of at least $a$. However, its vertical velocity is constant and small, since the deformation is small, while its affine length is bounded by focusing, since the expansion is negative. Hence there is no contact. In terms of $M$, this means that the time separation from a point slightly to the past of $p$ to any point of the front is at most $2a$, where $a$ is as small as desired (Lemma~\ref{lem:frontbound}). Here completeness is not used: the null segments are those which exist up to the contact point.

The next step converts this bound into the existence of incomplete timelike geodesics. The boundary of the chronological past of $\gamma\times\{0\}$ in $M\times\R$ is ruled by null geodesics. By the bound, close to $\gamma\times\{0\}$ this boundary cannot be vertical, so some of its generators have a non-zero vertical velocity. They project to maximizing timelike geodesics of $M$, whose total proper time is bounded by their initial height, which is small (Lemma~\ref{lem:raycore}). Under timelike completeness this is impossible, so the expansion at $p$ is non-negative (Theorem~\ref{thm:focus}). An independent proof, based on the volume of sets of timelike midpoints, is given in Appendix~\ref{app:volume}.

\paragraph{Smoothness near null lines (Section~\ref{sec:line}).} For a null line $\lambda$, the achronal boundaries $\partial I^\mp(\lambda)$ are semiconvex and semiconcave $C^0$ null hypersurfaces through $\lambda$ \cite{CDGH01,Minguzzi15}, with opposite signs of the expansion at their Alexandrov points, by the focusing theorem (Lemma~\ref{lem:sign}). In the cylinder coordinates of \cite{Minguzzi15} the expansion is the absolutely continuous part of the divergence of a vector field depending on the graph function and its gradient, and the singular part has a sign. A weak Harnack inequality and an open-closed argument then show that the connected components of $\partial I^\mp(\lambda)$ containing $\lambda$ coincide (Theorem~\ref{thm:mp}), and they form a smooth totally geodesic null hypersurface (Theorem~\ref{thm:localsplit}).

\paragraph{A smooth marginal cut (Section~\ref{sec:cut}).} Components of $N^+$ containing a null line are smooth and totally geodesic (Lemma~\ref{lem:prop}). A component reaching arbitrarily early times contains a null line, and only finitely many components meet the past of a fixed Cauchy hypersurface. Hence on an early Cauchy hypersurface $\Sigma$ every component of $N^+$ meeting $\Sigma$ is smooth and totally geodesic, and each component $A$ of $\Sigma\cap U^+$ is bounded by finitely many smooth closed hypersurfaces with vanishing expansion $\theta_{\nu+m}$, $m$ pointing into $A$ (Lemma~\ref{lem:cut}).

\paragraph{A non-positive collar (Section~\ref{sec:deform}).} The principal eigenvalue of the stability operator of marginally outer trapped surfaces \cite{AMS08}, together with a constant expansion foliation in the degenerate case \cite{GallowayLingPenrose}, gives at each boundary component either an inner collar foliated by leaves of non-positive expansion, or nearby inner graphs of strictly positive expansion (Lemma~\ref{lem:deform}). If the second alternative held at every component, cutting along these graphs would give a compact domain $K\subset A$ with strictly positive inward expansion. The past version of focusing bounds $\partial J^-(K)$ from below, while every earlier Cauchy hypersurface meets both $I^-(K)\subset U^+$ and $U^-$, hence meets $\partial J^-(K)$. So some component has a non-positive collar (Proposition~\ref{prop:collar}).

\paragraph{Lift and contact (Section~\ref{sec:bend}).} In $\tM=M\times\R$ with $\tg=g+dz^2$ the collar is embedded as a spacelike codimension-two surface $\mathcal S$, a graph $z=\zeta(s)$ over the collar with the cut at the top and the deepest leaf at height zero. The profile is chosen so that its curvature dominates the second-order errors and the expansion of $\mathcal S$ becomes strictly negative everywhere, and so that intermediate leaves rise arbitrarily high (Lemma~\ref{lem:bend}). Minimizing $b^+(y)-z$ over $\mathcal S$, that is, translating the graph of $b^+$ in $z$ until it last touches $\mathcal S$, gives an interior contact point, since $b^+=+\infty$ on the cut. The lift of a calibrated ray from there is a complete null geodesic which stays on the boundary of the future of $\mathcal S$ (Lemma~\ref{lem:lift} and Figure~\ref{fig:contact}). It is orthogonal to $\mathcal S$, so negative expansion and the null convergence condition of $\tM$ produce a focal point at finite affine parameter, beyond which the geodesic enters the chronological future of $\mathcal S$. This contradiction (Lemma~\ref{lem:contact}) proves the theorem.

\paragraph{Where completeness enters.} Timelike completeness is used in two different ways. In Section~\ref{sec:focus} it excludes the short timelike rays produced by a trapped patch, and so it replaces null completeness in the analysis of the horizon. In Section~\ref{sec:bend} it makes the calibrated rays, hence their null lifts, complete, which is what makes the final contact argument work. In neither step do we need the completeness of arbitrary null geodesics.

The two time directions play different roles. Future timelike completeness gives the function $b^+$, its finiteness domain $U^+$ with the horizon $N^+$, and the completeness of the $b^+$-calibrated rays. It is the only completeness assumption used in Section~\ref{sec:bend}. Moreover, through the focusing theorem, it gives the sign of the expansion of $\partial I^-(\lambda)$, where $\lambda$ is a null line.

Past timelike completeness is used in three places. First, it gives the function $b^-$ and its finiteness domain $U^-$. Since $U^-$ meets every Cauchy hypersurface, if $U^+\cap U^-=\emptyset$ then no Cauchy hypersurface is contained in $U^+$, a fact used in Sections~\ref{sec:cut} and~\ref{sec:deform}. Second, through the past version of the focusing theorem, it gives the sign of the expansion of $\partial I^+(\lambda)$, with which $\partial I^-(\lambda)$ is compared in Section~\ref{sec:line}. Thus the smoothness of the future horizon $N^+$ near its null lines depends on completeness in both time directions. Third, it gives the lower bound on $\partial J^-(K)$ used in Section~\ref{sec:deform} to find a non-positive collar.

Finally, once $U^+\cap U^-\ne\emptyset$, completeness in both directions ensures that the timelike line so obtained is complete, as required by the Lorentzian splitting theorem. Future timelike completeness alone would not imply the splitting, as shown by the spacetime $((0,+\infty)\times S,-dt^2+h)$, with $(S,h)$ compact and $\Ric_h\ge0$.

\paragraph{Where the curvature assumption enters.} Sections~\ref{sec:focus} and~\ref{sec:line} use only the lower bound \eqref{eq:R}. The full TCC is needed in the splitting criterion of Section~\ref{sec:CB}, in the final contact argument of Section~\ref{sec:bend} and in Appendix~\ref{app:volume}.

\section{Cauchy Busemann functions and a splitting criterion}\label{sec:CB}

Fix a smooth spacelike Cauchy hypersurface $S$ in the connected globally hyperbolic spacetime $(M,g)$, and suppose $S$ is compact. In this section $S$ denotes the reference hypersurface. A Cauchy slice chosen later in the proof need not coincide with it. For nonempty $A,B\subset M$ write $d(A,B)=\sup\{d(x,y):x\in A,\ y\in B\}$, suppressing braces for singleton sets. The signed distance from $S$ and its levels are
\[
d_S(x)=d(S,x)-d(x,S),\qquad S_s=\{x\in M:d_S(x)=s\}.
\]
Thus $S_0=S$. For $s>0$ the equation for $S_s$ is $d(S,x)=s$, and that for $S_{-s}$ is $d(x,S)=s$. Under future timelike completeness all the $S_s$ with $s>0$ are compact acausal Cauchy hypersurfaces. The corresponding statement for $s<0$ requires past timelike completeness \cite[Thm.~2.4]{MinguzziWall}.

\begin{definition}[Cauchy Busemann functions {\cite[Def.~3.2 and beginning of \S7]{MinguzziWall}}]
For $s>0$ put
\[
b^+_s(x)=s-d(x,S_s),\qquad b^-_s(x)=-s+d(S_{-s},x).
\]
In the future complete case define $b^+(x)=\lim_{s\to\infty}b^+_s(x)=\sup_{s>0}b^+_s(x)$. In the past complete case define $b^-(x)=\lim_{s\to\infty}b^-_s(x)=\inf_{s>0}b^-_s(x)$. The two families are respectively nondecreasing and nonincreasing in $s$. They obey $b^-\le d_S\le b^+$ whenever both functions are defined. The value $+\infty$ is allowed for $b^+$ and $-\infty$ for $b^-$. Set
\[
U^+=\{b^+<+\infty\},\qquad U^-=\{b^->-\infty\},\qquad N^\pm=\partial U^\pm.
\]
\end{definition}

These are the future and past cosmological developments and their horizons. The functions depend on $S$, whereas their finiteness domains do not.

For an extended-real-valued function $u$, a future-directed causal curve $\alpha$ is $u$-calibrated if $u$ is finite on its image and, for every two parameters $s<t$,
\[
u(\alpha(t))-u(\alpha(s))=L_g(\alpha|_{[s,t]}).
\]
Here $L_g$ is Lorentzian length. Both $b^+$ and $b^-$ satisfy the rushing inequality $u(y)\ge u(x)+d(x,y)$ when $x\le y$. Consequently a calibrated segment realizes the time separation of its endpoints \cite[Def.~3.2 and the ensuing discussion, Def.~5.2, Prop.~5.5, \S7]{MinguzziWall}.

\begin{theorem}[Developments and splitting criterion {\cite{MinguzziWall}}]\label{thm:minguzzi}
Let $(M,g)$ be a spacetime admitting a smooth compact spacelike Cauchy surface $S$. Then the following assertions hold.
\begin{enumerate}[label=\arabic*.]
\item Under future timelike completeness:
\begin{enumerate}[label=(\alph*)]
\item $U^+$ is a non-empty open past set ($I^-(U^+)=U^+$) meeting every Cauchy hypersurface;
\item $b^+$ is continuous with values in $(-\infty,+\infty]$; in particular $b^+(x_j)\to+\infty$ whenever $x_j\to x\in N^+$;
\item every $q\in U^+$ starts a future-complete unit-speed $b^+$-calibrated timelike ray;
\item the boundary $N^+$ is achronal, and each of its points starts a future-inextendible null geodesic contained in $N^+$.
\end{enumerate}
Interchanging past and future gives the corresponding statements for $U^-$, $b^-$, $N^-$ under past timelike completeness \cite[Prop.~3.7, Thm.~3.9, Prop.~5.6, Thm.~5.12, Prop.~5.15]{MinguzziWall}.
\item Under timelike completeness in both directions, the following conditions are equivalent:
\begin{enumerate}[label=(\alph*)]
\item $U^+\cap U^-\ne\emptyset$;
\item $\sup_{k\in\N}\{2k-d(S_{-k},S_k)\}<\infty$;
\item $b^+-b^-$ attains a finite global minimum.
\end{enumerate}
In that case some minimizer lies on $S$, and through every minimizer passes a complete timelike line. Under the timelike convergence condition these conditions are equivalent to isometric splitting as in Theorem~\ref{thm:main}. In particular, it suffices that $U^+$ contain a Cauchy hypersurface \cite[Thms.~7.2 and 7.3, Cor.~7.10]{MinguzziWall}.
\end{enumerate}
\end{theorem}

Here the passage from a complete timelike line to the product uses the classical Lorentzian splitting theorem, in the globally hyperbolic, timelike complete case of Eschenburg \cite{eschenburg1988splitting}; see also \cite{galloway1989lorentzian,newman1990proof} and \cite[Thm.~1]{Quintetsmooth}. The product slices are Cauchy and hence compact here. For any $X$ tangent to a product slice, choose $a>|X|_h$ and apply timelike convergence to $a\partial_t+X$ to obtain $\Ric_h(X,X)\ge0$.

We will also use the following consequence of calibration in the spacelike product. Its completeness assertion follows from completeness of the timelike ray in $M$ and applies to this particular null geodesic of the product.

\begin{lemma}[Lift of calibrated rays {\cite[Lem.~8.1]{MinguzziVA}}]\label{lem:lift}
Let $(M,g)$ be a future timelike geodesically complete
spacetime admitting a smooth compact spacelike Cauchy
hypersurface $S$. Let $b^+$ be the corresponding future
Cauchy Busemann function and $U^+$ its finiteness domain.
Equip $\tM=M\times\R$ with $\tg=g+dz^2$ and use the
time orientation of $M$. Let $D\subset\tM$ be compact and meet $U^+\times\R$. The function $(y,z)\mapsto b^+(y)-z$ has a finite minimum on $D$. At each minimizer $(q,z_q)$, one has $q\in U^+$. If $\alpha:[0,\infty)\to U^+$ is any future unit-speed $b^+$-calibrated ray from $q$, then
\[
\ell(t)=(\alpha(t),z_q+t),\qquad 0\le t<\infty,
\]
is an affinely parametrized null geodesic in $J^+_{\tM}(D)\setminus I^+_{\tM}(D)$.
\end{lemma}

To use the criterion, suppose the developments are disjoint. We shall find an early slice $\Sigma$ on which the boundary in $\Sigma$ of a component of $U^+ \cap \Sigma$ is smooth and marginal (Lemma~\ref{lem:cut}). If every boundary component can be moved inward to acquire positive expansion, past focusing gives a contradiction. The remaining possibility is a collar of nonpositive expansion. The lift just described supplies a complete future null normal against which to test a deformation of that collar.

\section{Null fronts and short timelike rays}\label{sec:focus}

Let $A$ be a compact set and suppose that a null geodesic $\gamma$, starting from $A$, remains on the front $J^+(A)\setminus I^+(A)$ for all its future development. If the expansion of $A$ in the direction of $\gamma$ is negative, then under the NCC the null Raychaudhuri equation bounds the affine length of $\gamma$. This is the classical mechanism behind Penrose's theorem, and it gives a contradiction if null geodesics are complete. Since null completeness is not at our disposal, we look for a consequence on timelike geodesics. We shall prove that $\gamma$ is approximated, from its chronological past, by future-inextendible maximizing timelike geodesics of arbitrarily small proper time.

The argument has two parts, which are of different nature. The first one is purely causal, and it is applied to the spacelike product $M\times\R$: if the time separation from $x$ to $\gamma$ tends to zero for $x\to q\in\gamma$, then there are short timelike rays near $q$ (Lemma~\ref{lem:raycore}). The second part uses curvature, and shows that this decay of the time separation actually occurs near a trapped patch (Lemma~\ref{lem:frontbound}). The two parts are joined in Proposition~\ref{prop:shortrays}, from which the focusing theorem and the timelike Penrose theorem follow easily.

\subsection{Terminology and the curvature assumption}\label{subsec:curv}

A \emph{future timelike ray} is a future-inextendible timelike geodesic with a starting point which maximizes the Lorentzian length between each pair of its points. It is \emph{complete} if its length is infinite. We shall often assume that all future timelike rays are complete. This is weaker than future timelike geodesic completeness, as nothing is required on geodesics which are not maximizing. For a set $A\subseteq M$ we write
\[
E^+(A)=J^+(A)\setminus I^+(A).
\]
A \emph{future null $A$-ray} is a future-inextendible null geodesic which starts from a point of $A$ and is contained in $E^+(A)$. By push-up it is achronal. Past rays are defined dually.

Throughout this section the curvature assumption is \eqref{eq:R}, namely the existence of a constant $\beta\ge0$ such that $\Ric(v,v)\ge \beta\,g(v,v)$ for every timelike vector $v$. The next observation clarifies its relation with the NCC.

\begin{remark}\label{rem:RNCC}
The NCC is equivalent to the validity of \eqref{eq:R} with the constant $\beta$ replaced by a locally bounded function on $M$ (see McCann
\cite[Cor.~27 and Rem.~28]{McCann2024}). One direction is clear by continuity. For the other, let $(e_0,\dots,e_n)$ be a local orthonormal frame with $e_0$ timelike. A unit timelike vector can be written, up to sign, as $v=\cosh\chi\, e_0+\sinh\chi\, m$, with $\chi\ge0$ and $m$ a unit vector orthogonal to $e_0$. With the null vectors $k=e_0+m$, $l=e_0-m$ we have $v=\tfrac12(e^{\chi}k+e^{-\chi}l)$, thus under the NCC
\[
\Ric(v,v)=\tfrac14e^{2\chi}\Ric(k,k)+\tfrac12\Ric(k,l)+\tfrac14e^{-2\chi}\Ric(l,l)\ge\tfrac12\Ric(k,l).
\]
Over a compact subset of the domain of the frame the right-hand side is bounded, since $k$ and $l$ vary in a compact set. So the content of \eqref{eq:R}, compared with the NCC, is that the lower bound is uniform over the spacetime. This is what we need, as the null generators which we study leave every compact set.
\end{remark}

\subsection{Generators from a boundary patch}

We recall how the null geodesics lying on the front of a compact set start from it. The result is well known, but we need a version which is local and which distinguishes between the two sides of the boundary, so we include the proof.

Let $\Sigma$ be a smooth spacelike Cauchy hypersurface, with induced Riemannian metric $h$ and future unit normal $\nu$. Given $K\subseteq\Sigma$ compact, we write $\partial_\Sigma K$ for its boundary in the relative topology of $\Sigma$. We say that $K$ has \emph{smooth boundary near} $x\in\partial_\Sigma K$ if there is a neighbourhood $U$ of $x$ in $\Sigma$ such that $K\cap U$ is a regular domain in $U$ in the sense of \cite[Ch.~5]{LeeSmoothManifolds}. Concretely, there is a \emph{defining function} for $K\cap U$, namely a smooth function $\phi:U\to\R$ with $K\cap U=\{\phi\le0\}$ and $d\phi\ne0$ on $\{\phi=0\}$. Then $C:=U\cap\partial_\Sigma K$ is a smooth hypersurface of $\Sigma$, called a \emph{boundary patch}, with outward unit normal $m=\nabla^\Sigma\phi/|\nabla^\Sigma\phi|_h$. It is a spacelike codimension-two submanifold of $M$, with future null normals $\nu+m$ (outward) and $\nu-m$ (inward), whose expansions are defined as in Section~\ref{subsection: notation conventions}.

\begin{lemma}[Null generators from a boundary patch]\label{lem:patch}
Let $\Sigma$ be a smooth spacelike Cauchy hypersurface in $(M,g)$. Let $K\subseteq\Sigma$ be compact, $x\in K$, and
\[
y\in J^+(x)\setminus\big(\{x\}\cup I^+(K)\big).
\]
Then $x\in\partial_\Sigma K$, and every future-directed causal curve from $x$ to $y$ is, up to reparametrization, an achronal null geodesic contained in $J^+(K)\setminus I^+(K)$. If moreover $K$ has smooth boundary near $x$, then each such geodesic admits an affine parametrization $\gamma:[0,b]\to M$ with
\[
\gamma(0)=x,\qquad\dot\gamma(0)=\nu_x+m_x,\qquad\gamma(b)=y,
\]
and there is no focal point of the boundary patch $C$ along $\gamma$ at any parameter $t\in(0,b)$. The time-dual statement holds for $y\in J^-(x)\setminus(\{x\}\cup I^-(K))$, with initial velocity $-\nu_x+m_x$.
\end{lemma}

\begin{proof}
The idea is that $x$ must minimize, among the points of $K$ close to it, the squared interval from a nearby point of the segment, and the first variation then determines the initial direction.

Fix a future-directed causal curve from $x$ to $y$. Every point of it belongs to $J^+(K)$. If some point belonged to $I^+(K)$, then $y\in I^+(K)$ by push-up, contrary to the assumption. Likewise, if two points $a,b$ of the curve satisfied $a\ll b$, then $x\le a\ll b\le y$ would give $y\in I^+(K)$. Thus the curve is achronal, hence, up to reparametrization, a null geodesic \cite[Ch.~10, Prop.~46]{ONeill}, and it lies in $J^+(K)\setminus I^+(K)$.

Choose an affine parametrization $\gamma:[0,b]\to M$ from $x$ to $y$ such that $g(\dot\gamma(0),\nu_x)=-1$. Since $\dot\gamma(0)$ is null, we may write
\[
\dot\gamma(0)=\nu_x+u,\qquad u\in T_x\Sigma,\qquad|u|_h=1.
\]
Choose a convex normal neighbourhood $W$ of $x$ and $\delta\in(0,b)$ so small that $\gamma([0,\delta])\subseteq W$. Put $z:=\gamma(\delta)$ and, writing $\log^W_z(p)$ for the initial velocity of the geodesic in $W$ from $z$ to $p$, parametrized on $[0,1]$, define
\[
F(p):=g_z\bigl(\log^W_z(p),\log^W_z(p)\bigr),\qquad p\in W.
\]
Then $F(x)=0$. Since $\log^W_z(x)$ is past-directed null and non-zero, for $p$ sufficiently near $x$ the inequality $F(p)<0$ implies that $\log^W_z(p)$ is past-directed timelike, hence $p\ll z\le y$. As $y\notin I^+(K)$, the restriction $F|_{K\cap W}$ has a local minimum at $x$.

The geodesic from $z$ back to $x$, parametrized on $[0,1]$, has terminal velocity $-\delta\dot\gamma(0)$. By the Gauss lemma \cite[Thm.~2.6, Eq.~(2.6)]{MinguzziCausality}, for $w\in T_x\Sigma$,
\[
dF_x(w)=-2\delta\,g(\dot\gamma(0),w)=-2\delta\,h(u,w).
\]
If $x$ were interior to $K$ in $\Sigma$, the minimum would give $dF_x(u)=0$, whereas $dF_x(u)=-2\delta$. Thus $x\in\partial_\Sigma K$.

Suppose now that $K$ has smooth boundary near $x$. Since $C\subseteq K$, the restriction $F|_{C\cap W}$ has a local minimum at $x$, so $h(u,w)=0$ for every $w\in T_xC$ and $u=\pm m_x$. To determine the sign, take a smooth curve in $\Sigma$ starting at $x$ with initial velocity $-m_x$. Since $d\phi_x(-m_x)=-|\nabla^\Sigma\phi(x)|_h<0$, the curve enters $K$ for small positive parameter, and the one-sided derivative of $F$ along it satisfies
\[
0\le dF_x(-m_x)=2\delta\,h(u,m_x).
\]
Hence $u=m_x$.

Finally, if there were a focal point of $C$ along $\gamma$ strictly before $y$, then \cite[Thm.~6.16(a)]{MinguzziCausality}, applied to the null geodesics issuing orthogonally from $C$, would give a future-directed timelike curve from a point of $C$ to $y$. Since $C\subseteq K$, this would imply $y\in I^+(K)$. The time-dual statement follows by reversing the time orientation.
\end{proof}

\subsection{The past of a null ray in the spacelike product}\label{subsec:core}

This subsection contains the causal part of the argument. No curvature assumption is used.

Consider the product $(\tM,\tg)=(M\times\R,g+dz^2)$, with the time orientation induced by the projection to $M$. It is globally hyperbolic \cite[Thm.~5.11]{MinguzziCausality}. We call \emph{height} the coordinate $z$ of the factor $\R$. The causal structure of the product contains more information than that of $M$, since it knows about the time separation of $g$. Indeed, for $x,y\in M$ and $z,w\in\R$,
\begin{equation}\label{eq:lifting}
(x,z)\ll(y,w)\ \text{ in }\tM\quad\Longleftrightarrow\quad x\ll y\ \text{ in } M\ \text{ and }\ |w-z|<d(x,y).
\end{equation}
In one direction, if $(\sigma,\zeta)$ is a timelike curve of $\tM$, then $-g(\dot\sigma,\dot\sigma)>\dot\zeta^2$, so its projection $\sigma$ is timelike with length larger than the absolute change of height. In the other direction, take a timelike curve of $M$ from $x$ to $y$ of length larger than $|w-z|$, and let the height vary along it proportionally to proper time. The resulting curve is timelike.

Let $\gamma$ be a future null ray of $M$, that is, a future-inextendible achronal null geodesic with a starting point. We put
\[
 P=I^-(\gamma),\qquad
 r_\gamma(x)=\sup_{y\in\gamma}d(x,y),\qquad
 \widetilde P=I^-_{\tM}(\gamma\times\{0\}).
\]
The function $r_\gamma$ measures the proper time available between $x$ and $\gamma$. It is positive precisely on $P$, and the value $+\infty$ is allowed. By achronality $\gamma\subset\partial P$, and by \eqref{eq:lifting}
\begin{equation}\label{eq:liftedpast}
 \widetilde P=\{(x,z): x\in P,\ |z|<r_\gamma(x)\}.
\end{equation}
In other words, the past of the horizontal lift of $\gamma$ has over each point $x\in P$ a vertical width $2r_\gamma(x)$. If $r_\gamma$ is bounded away from zero near a point $q\in\gamma$, then the boundary of $\widetilde P$ is vertical near $(q,0)$, and it is ruled by copies of the null generators of $\partial P$. The next lemma shows that in the opposite case the boundary of $\widetilde P$ has also generators of a second type, which project to timelike rays of $M$.

\begin{lemma}[Timelike rays from the past of a lifted null ray]\label{lem:raycore}
Let $\gamma$ be a future null ray and let $q\in\gamma$. The following conditions are equivalent:
\begin{enumerate}[label=\textup{(\roman*)}]
\item $\liminf_{P\ni x\to q}r_\gamma(x)=0$;
\item there are no neighbourhood $V$ of $q$ and $b>0$ for which
\begin{equation}\label{eq:cylinder}
 \widetilde P\cap(V\times(-b,b))=(P\cap V)\times(-b,b).
\end{equation}
\end{enumerate}
If they hold, there is a sequence of future timelike rays $\sigma_i$ contained in $P$ such that
\begin{equation}\label{eq:short}
 \sigma_i(0)\longrightarrow q,\qquad
 0<L_g(\sigma_i)\longrightarrow0,
\end{equation}
where $L_g$ is the Lorentzian length. If, moreover, $q$ is not the starting point of $\gamma$, then the rays $\sigma_i$, parametrized by the arclength of a complete auxiliary Riemannian metric, converge locally uniformly to the portion of $\gamma$ to the future of $q$.
\end{lemma}

\begin{proof}
By \eqref{eq:liftedpast} the identity \eqref{eq:cylinder} means that $r_\gamma\ge b$ on $P\cap V$. This proves the equivalence. Assume from now on that (i) and (ii) hold.

\emph{Step 1. The boundary of $\widetilde P$ as a graph.} Take Gaussian coordinates $(t,y)$ of $M$ near $q$, with $\partial_t$ future directed, and use the coordinates $(t,y,z)$ on $\tM$. The point $(q,0)$ belongs to $\partial\widetilde P$, since it belongs to the closure of $P\times\{0\}\subset\widetilde P$ but not to $\widetilde P$. As $\widetilde P$ is an open past set, its boundary is an achronal hypersurface, which near $(q,0)$ is the graph $t=B(y,z)$ of a Lipschitz function, with $\widetilde P$ below the graph. We take the coordinate box symmetric with respect to $z\mapsto-z$. By \eqref{eq:liftedpast} the section of $\widetilde P$ at height $z$ depends only on $|z|$ and shrinks as $|z|$ increases, thus $B$ is even in $z$ and non-increasing for $z>0$.

\emph{Step 2. Points of the boundary with $\partial_zB<0$.} We claim that in every neighbourhood of $(q,0)$ there is a point of the graph with $z>0$ at which $B$ is differentiable and $\partial_zB<0$. In every coordinate box as above the function $B$ must depend on $z$, otherwise \eqref{eq:cylinder} would hold for the corresponding $V$ and $b$, against (ii). So $B(y_0,0)>B(y_0,z_1)$ for some $y_0$ and $z_1>0$, and by continuity $B(y_0,z_0)>B(y_0,z_1)$ for some $0<z_0<z_1$. Again by continuity the inequality $B(y,z_0)>B(y,z_1)$ holds for $y$ in an open set $O$. For each $y\in O$ the function $B(y,\cdot)$ is Lipschitz, hence it is the integral of its derivative, which must be negative on a subset of $(z_0,z_1)$ of positive measure. By Fubini's theorem $\partial_zB<0$ on a subset of $O\times(z_0,z_1)$ of positive measure, and by Rademacher's theorem almost every point of this subset is a point of differentiability of $B$.

\emph{Step 3. The null generators from these points.} Let $w=(x,z)$ be one of the points found in Step~2. We claim that a future-inextendible null geodesic starts from $w$ and is contained in $\partial\widetilde P$. Let $w_j\in\widetilde P$ with $w_j\to w$. Each $w_j$ precedes chronologically some point of $\gamma\times\{0\}$, and hence, by push-up, all the subsequent points. So we can join $w_j$ to $(y_j,0)$ with a timelike curve contained in $\widetilde P$ up to its endpoint, where the points $y_j\in\gamma$ are chosen so as to tend to the future end of $\gamma$. By global hyperbolicity they escape every compact set. The limit curve theorem \cite[Thm.~2.51]{MinguzziCausality} gives a future-inextendible causal curve $\eta$ which starts from $w$ and is contained in the closure of $\widetilde P$. It does not enter $\widetilde P$, otherwise $w\in\widetilde P$ since $\widetilde P$ is an open past set. Thus $\eta$ is contained in the achronal set $\partial\widetilde P$, so it is, up to parametrization, a null geodesic.

We determine the initial direction of $\eta$. At $w$ the tangent hyperplane to the graph contains the tangent vector to $\eta$, which is null, and by achronality it does not contain timelike vectors. So it is a null hyperplane, and it contains just one null direction, that of its normal $-\nabla^{\tg}(t-B)$, which is future directed. The vertical component of this vector is $\partial_zB$, which is negative at $w$.

\emph{Step 4. Projection to $M$.} Parametrize $\eta=(\sigma,\zeta)$ affinely. In the product metric $\sigma$ is a geodesic of $M$ and $\dot\zeta$ is constant. By Step~3 this constant is negative. Since $\eta$ is null, $g(\dot\sigma,\dot\sigma)=-\dot\zeta^2<0$, so $\sigma$ is timelike, and on each segment
\begin{equation}\label{eq:heightlength}
\text{proper time of }\sigma=\text{height lost by }\eta .
\end{equation}
The geodesic $\sigma$ is maximizing. Indeed, if there were a longer timelike curve between two of its points, its length would be larger than the corresponding change of height, and by \eqref{eq:lifting} the two corresponding points of $\eta$ would be chronologically related, against the achronality of $\partial\widetilde P$.

\emph{Step 5. The projection stays in $P$ and is short.} By construction $\sigma$ is contained in $\overline P$. Each of its points chronologically precedes a later one, and $I^-(\overline P)\subseteq P$, thus $\sigma$ is contained in $P$. It follows that $\eta$ cannot reach the height $z=0$, for $P\times\{0\}\subset\widetilde P$ by \eqref{eq:liftedpast}, while $\eta$ does not intersect $\widetilde P$. So the height is positive along $\eta$, and by \eqref{eq:heightlength} the total proper time of $\sigma$ is not larger than the initial height $z$. Moreover, $\sigma$ is future inextendible: if it had a future endpoint then $\eta$ would have one too, since $\zeta$ is monotone and bounded. We conclude that $\sigma$ is a future timelike ray of length at most $z$. Letting $w\to(q,0)$ we get the sequence \eqref{eq:short}.

\emph{Step 6. Convergence to $\gamma$.} Suppose that $q$ is not the starting point of $\gamma$. Parametrize the rays $\sigma_i$ with the arclength of a complete auxiliary Riemannian metric. Since they are inextendible, the parameter ranges over $[0,\infty)$. By the limit curve theorem, from each subsequence we can extract a further subsequence converging locally uniformly to a future-inextendible causal curve $\sigma$ which starts from $q$ and is contained in $\overline P$. Observe that $\overline P\cap I^+(\gamma)=\emptyset$, otherwise the open set $I^+(\gamma)$ would intersect $P=I^-(\gamma)$ and $\gamma$ would not be achronal. Let us join the portion of $\gamma$ before $q$ with $\sigma$. If two points $a\ll b$ of this curve were chronologically related, then $b\in I^+(\gamma)$ by push-up, a contradiction since the whole curve is contained in $\overline P$. So the curve is achronal, hence a null geodesic without corners. In particular, there is no corner at $q$, and $\sigma$ is the continuation of $\gamma$. Passing to a further subsequence, we may assume that
the initial velocities $\dot\sigma_i(0)$ converge,
since they have unit norm with respect to the
auxiliary Riemannian metric $h$. By smooth dependence
on initial conditions for the geodesic equation
reparametrized by $h$-arclength, the limit $\sigma$
is also parametrized by $h$-arclength. As the limit does not depend on the subsequence, the whole sequence converges.
\end{proof}

\begin{remark}\label{rem:finitecompact}
If one is just interested in the existence of some incomplete timelike ray, without information on its position and length, it is sufficient that $r_\gamma(x)<\infty$ at one point $x\in P$. In fact, choose $y\in P$ with $x\ll y$. A tail of $\gamma$ is contained in the set $J^+(y)\cap\{d(x,\cdot)\le r_\gamma(x)\}$. If all future timelike rays were complete this set would be compact, by a recent result of Heidenreich and Lange \cite[Thm.~2]{HeidenreichLange}, but $\gamma$ escapes every compact set.
\end{remark}

\subsection{Time separation from a trapped patch to its front}\label{subsec:frontbound}

We now come to the estimate which uses curvature. We treat together two cases: that of a trapped surface, and that of the boundary of a region of a Cauchy hypersurface which is trapped in just one direction. The former is relevant for Penrose's theorem, the latter is the one needed for the splitting theorem.

\begin{lemma}[Time separation near a trapped patch]\label{lem:frontbound}
Let $(M,g)$ be a globally hyperbolic spacetime of dimension $n+1$, $n\ge2$, satisfying \eqref{eq:R}. Let $A\subset M$ be compact and let $p\in A$. Assume one of the following conditions.
\begin{enumerate}[label=\textup{(\alph*)}]
\item Near $p$ the set $A$ is a smooth spacelike submanifold of codimension two without boundary, and both its future null expansions are negative at $p$.
\item $A=K$ is a compact subset of a smooth spacelike Cauchy hypersurface $\Sigma$, with smooth boundary near $p\in\partial_\Sigma K$, and $\theta_{\nu+m}(\partial_\Sigma K)(p)<0$, where $m$ is the outward unit normal.
\end{enumerate}
Let $T$ be a smooth future-directed unit timelike vector field near $p$, equal to $\nu$ on $\Sigma$ in case \textup{(b)}, and let $\Phi$ be its local flow. Then there are constants $D,s_0>0$ such that
\begin{equation}\label{eq:frontbound}
 d(\Phi_{-s}(p),y)\le D\sqrt{s}
 \qquad\text{for every } 0<s<s_0 \text{ and every } y\in M\setminus I^+(A).
\end{equation}
In particular, the bound holds, with the same constants, for all the points $y\in E^+(A)$.
\end{lemma}

The important point is the uniformity in $y$, as we shall apply the estimate to points $y$ which go to infinity along the front. Observe also that no relation is required between the constant $\beta$ of \eqref{eq:R} and the size of the expansion at $p$.

Before giving the proof let us explain why the product helps. By \eqref{eq:lifting}, in order to show that $d(\Phi_{-s}(p),y)\le2a$ it is sufficient to show that the point $(\Phi_{-s}(p),0)$ does not precede chronologically $(y,2a)$. So a bound on a time separation becomes a statement on causal relations in $\tM$, to which the usual focusing arguments for null geodesics can be applied.

\begin{proof}
\emph{Step 1. The deformation.} Choose a smooth cutoff function $0\le\psi\le1$ on $M$, supported in a small neighbourhood of $p$, with $\psi(p)=1$, and a smooth cutoff function $0\le\chi\le1$ on $\R$, with compact support in $(-1,1)$ and $\chi(0)=1$. For $0<a\le1$ let $\chi_a(z)=\chi(z/a)$. In $\tM$ we consider the maps and the compact sets
\[
 F_s(x,z)=\bigl(\Phi_{-s\psi(x)\chi_a(z)}(x),z\bigr),\qquad
 A_s=F_s\bigl(A\times[-a,a]\bigr),
\]
where $F_s$ is the identity where $\psi\chi_a=0$. So $A_0=A\times[-a,a]$, and $A_s$ is obtained by pushing $A_0$ to the past near $(p,0)$, while its ends at $z=\pm a$ are kept fixed. We consider only parameters
\begin{equation}\label{eq:rangeofs}
0\le s\le\kappa a^2,
\end{equation}
where the constant $\kappa\in(0,1]$ will be chosen below, independently of $a$. The reason for this choice is that each derivative of $\chi_a$ costs a factor $1/a$. Thus, under \eqref{eq:rangeofs}, the displacement $s\psi\chi_a$ and all its derivatives up to the second order are bounded by a constant times $\kappa$, uniformly in $a\in(0,1]$. Consequently, for small $\kappa$ the map $F_s$ is $C^2$-close to the identity, uniformly in $a$, and it is an embedding near the support of the displacement.

\emph{Step 2. The expansion of the deformed patch.} Let $C$ be the patch of $A$ near $p$ in case (a), and the boundary patch of $K$ near $p$ in case (b), and let $C_s=F_s(C\times(-a,a))$. This is a submanifold of $\tM$ of codimension two, hence of dimension $n$. We write a future null normal to it as $k=(v,w)$, with $v$ tangent to $M$ and $w\in\R$ its vertical component, and we normalize it at the starting point with $-g(v,T)=1$.

For $s=0$ the submanifold is $C\times(-a,a)$. Its null normals are horizontal, and since the direction $\partial_z$ is parallel it does not contribute to the expansion, so the expansions of $C\times(-a,a)$ are those of $C$. In case (a) we consider both null normals of $C_s$. In case (b) we consider the outward one, namely that which continues $(\nu+m,0)$. In this case, near the support of the displacement, the set $A_s$ is a domain in the hypersurface $F_s(\Sigma\times\R)$, which is spacelike for small $\kappa$, and $C_s$ is its boundary there.

We restrict the support of $\psi$ so that, for $s=0$, the expansions under consideration are not larger than $-2c$ on it, for some constant $c>0$. The expansion depends continuously on the point, on the normalized normal, and on the derivatives up to the second order of the embedding, thus by Step~1 we can choose $\kappa$ so small that
\begin{equation}\label{eq:expdeformed}
 \theta_k(C_s)\le-c<0
\end{equation}
on the moving part of $C_s$, for all $a\in(0,1]$ and all $s$ as in \eqref{eq:rangeofs}. The constants $c$ and $\kappa$ do not depend on $a$, and the inequality is preserved if $\kappa$ is decreased further.

\emph{Step 3. The first contact.} Fix a point $y\notin I^+(A)$ and let $Y=(y,2a)$. We want to prove that $Y\notin J^+_{\tM}(A_s)$ for all $s$ as in \eqref{eq:rangeofs}. For $s=0$ this is true, since a causal curve from a point of $A\times[-a,a]$ to $Y$ changes its height by at least $a>0$, so its projection has positive length, which would imply $y\in I^+(A)$.

Suppose, by contradiction, that $Y\in J^+_{\tM}(A_s)$ for some $s$. The set of the parameters with this property is closed, since the causal relation is closed and $A$ is compact. So there is a first parameter $r\in(0,\kappa a^2]$ with $Y\in J^+_{\tM}(A_r)$. We have $Y\notin I^+_{\tM}(A_r)$. Indeed, if $F_r(x,z)\ll Y$, then $F_{r'}(x,z)\ll Y$ for $r'<r$ sufficiently close to $r$, as the chronological relation is open, against the choice of $r$. Let $F_r(x,z)$, with $x\in A$ and $z\in[-a,a]$, be the starting point of a causal curve which reaches $Y$. It is a point which has been moved, namely $\psi(x)\chi_a(z)>0$, otherwise $Y$ could be reached already for $s=0$.

We are in the situation of Lemma~\ref{lem:patch}, with $A_r$ in place of $K$. Its proof is local at the starting point, thus it applies to the hypersurface $F_r(\Sigma\times\R)$ in case (b), and in case (a) the same first variation argument applies to the submanifold $C_r$ (there is no side to be distinguished, which is the reason for assuming that both expansions are negative). We conclude that the causal curve is a null geodesic segment, that its starting point belongs to $C_r$, that it is orthogonal to $C_r$, outward in case (b), and that it has no point focal to $C_r$ before $Y$. We parametrize it affinely with the initial tangent $k=(v,w)$ normalized as in Step~2, and denote by $\lambda$ the value of the parameter at $Y$.

\emph{Step 4. The vertical velocity is small.} The velocity of a curve $z\mapsto F_r(x,z)$ is
\[
dF_r(\partial_z)=\bigl(-r\psi(x)\chi_a'(z)\,T,\,1\bigr).
\]
It is tangent to $C_r$, so it is orthogonal to $k$. As $g(v,T)=-1$, this gives $w=-r\psi(x)\chi_a'(z)$. From $r\le\kappa a^2$ and $|\chi_a'|\le\|\chi'\|_\infty/a$ we get
\begin{equation}\label{eq:wsmall}
|w|\le\kappa a\,\|\chi'\|_\infty .
\end{equation}
In the product metric the vertical component of the tangent vector of a geodesic is constant, so the bound \eqref{eq:wsmall} holds along the whole segment.

\emph{Step 5. The affine length is bounded.} Let us still denote by $k=(v,w)$ the tangent vector along the segment. As $k$ is null, $g(v,v)=-w^2$. Since the factor $\R$ is flat, the curvature assumption gives
\begin{equation}\label{eq:productric}
 \Ric_{\tg}(k,k)=\Ric_g(v,v)\ge \beta\,g(v,v)=-\beta\,w^2,
\end{equation}
where for $w=0$ the vector $v$ is null and the inequality holds by the NCC. So the possible violation of the null convergence condition in the product is quadratic in the vertical velocity, which is small and constant. This is the reason why it can be controlled along the whole segment, no matter how far $Y$ is. Precisely, we decrease $\kappa$ so that
\begin{equation}\label{eq:kappa}
 \beta\kappa^2\|\chi'\|_\infty^2\le\frac{c^2}{2n}\qquad\text{and}\qquad 2n\kappa\,\|\chi'\|_\infty<c .
\end{equation}
The first condition with \eqref{eq:wsmall} and $a\le1$ gives $\beta w^2\le c^2/(2n)$. Let $\theta$ be the expansion along the segment of the null geodesics normal to $C_r$. It is finite on $[0,\lambda)$, since there are no focal points there. The dimension of the screen is $n=\dim C_r$, thus by the null Raychaudhuri equation \cite[Eq.~(6.13)]{MinguzziCausality} and \eqref{eq:productric}
\[
 \theta'\le-\frac{\theta^2}{n}+\beta w^2\le-\frac{\theta^2}{n}+\frac{c^2}{2n},\qquad \theta(0)\le-c .
\]
When $\theta=-c$ the right-hand side is negative, so the inequality $\theta\le-c$ is preserved along the segment. But then $c^2\le\theta^2$, and we get $\theta'\le-\theta^2/(2n)$, that is, $(1/\theta)'\ge1/(2n)$. By integration
\[
0>\frac1{\theta(t)}\ge-\frac1c+\frac{t}{2n}\qquad\text{for } t\in[0,\lambda),
\]
hence $\lambda\le2n/c$.

\emph{Step 6. Conclusion.} The segment starts at the height $z\le a$ and reaches the height $2a$ with the constant vertical velocity $w$. So by Step~5, \eqref{eq:wsmall} and the second condition in \eqref{eq:kappa},
\[
 a\le 2a-z=\lambda w\le\frac{2n}{c}\,\kappa a\,\|\chi'\|_\infty<a,
\]
a contradiction. This proves that $(y,2a)\notin J^+_{\tM}(A_s)$ for every $y\notin I^+(A)$, every $a\in(0,1]$ and every $0\le s\le\kappa a^2$.

As $\psi(p)=\chi_a(0)=1$, the point $(\Phi_{-s}(p),0)$ belongs to $A_s$, thus it does not precede $(y,2a)$, and by \eqref{eq:lifting} we have $d(\Phi_{-s}(p),y)\le2a$. Finally, given $0<s<\kappa$ we choose $a=\sqrt{s/\kappa}$, which gives \eqref{eq:frontbound} with $D=2/\sqrt\kappa$ and $s_0=\kappa$.
\end{proof}

\begin{remark}[Optimality of the exponent]\label{rem:sharp}
The exponent $1/2$ in \eqref{eq:frontbound} cannot be improved whenever a non-trivial null segment starting from $p$ lies on the front $E^+(A)$. Let $k$ be the initial tangent of the segment, normalized with $-g(T_p,k)=1$, and let $y=\exp_p(\delta k)$, where $\delta>0$ is fixed and so small that $y$ belongs to the segment and to a convex normal neighbourhood of $p$. By the Gauss lemma the squared proper time of the geodesic from $\Phi_{-s}(p)$ to $y$ contained in this neighbourhood is
\[
 -g_y\bigl(\log_y(\Phi_{-s}(p)),\log_y(\Phi_{-s}(p))\bigr)
 =2\delta s+O(s^2).
\]
So $d(\Phi_{-s}(p),y)\ge\sqrt{\delta s}$ for small $s$.
\end{remark}

\subsection{Short timelike rays and the focusing theorem}\label{subsec:focus}

We can now join the causal and the curvature parts of the argument.

\begin{proposition}[Rays at a trapped patch]\label{prop:shortrays}
Under the hypotheses of Lemma~\ref{lem:frontbound}, let $\gamma$ be a future null $A$-ray starting from $p$. Then $\gamma$ has finite affine length and, for every $q\in\gamma$,
\begin{equation}\label{eq:raylimit}
 \lim_{I^-(\gamma)\ni x\to q} r_\gamma(x)=0,
\end{equation}
where $r_\gamma(x)=\sup_{y\in\gamma}d(x,y)$. In particular, there are future timelike rays $\sigma_i\subset I^-(\gamma)$ as in Lemma~\ref{lem:raycore}, with $\sigma_i(0)\to q$ and $L_g(\sigma_i)\to0$, and they do not intersect $J^+(A)$.
\end{proposition}

\begin{proof}
We start with the affine length of $\gamma$, for which the argument is the classical one. By Lemma~\ref{lem:patch}, or by its first variation argument in case (a), the ray $\gamma$ is orthogonal to the patch at $p$, and it points outwards in case (b). So the expansion of the patch in the direction of $\gamma$ is negative. By the NCC and the null Raychaudhuri equation, now with a screen of dimension $n-1$, a point focal to the patch would appear within a finite value of the affine parameter, if $\gamma$ were defined up to there. After the focal point $\gamma$ would enter $I^+(A)$ \cite[Prop.~6.13 and Thm.~6.16]{MinguzziCausality}, which is excluded as $\gamma\subset E^+(A)$. So $\gamma$ is not defined up to that value of the parameter.

We prove \eqref{eq:raylimit}. Let $q\in\gamma$, and consider the points $p_s=\Phi_{-s}(p)$ for small $s>0$. As $p_s\ll p\le q$, the set $I^+(p_s)$ is a neighbourhood of $q$. Let $x\in I^+(p_s)\cap I^-(\gamma)$. If $y\in\gamma$ and $x\le y$, the reverse triangle inequality gives $d(x,y)\le d(p_s,y)$, and this is true also if $x\not\le y$, for then $d(x,y)=0$. As $\gamma\subset E^+(A)$, the bound \eqref{eq:frontbound} applies to all the points $y\in\gamma$, hence
\[
 r_\gamma(x)\le\sup_{y\in\gamma}d(p_s,y)\le D\sqrt s
 \qquad\text{for all } x\in I^+(p_s)\cap I^-(\gamma).
\]
Since $s$ is arbitrarily small, this proves \eqref{eq:raylimit}. The existence of the rays $\sigma_i$ follows from Lemma~\ref{lem:raycore}. Finally, if $x\in I^-(\gamma)\cap J^+(A)$ then by push-up $\gamma$ intersects $I^+(A)$, a contradiction. So $I^-(\gamma)$, which contains the rays $\sigma_i$, does not intersect $J^+(A)$.
\end{proof}

The next theorem is the form of focusing which we need for the study of the horizon.

\begin{theorem}[Focusing under timelike completeness]\label{thm:focus}
Let $(M,g)$ be a globally hyperbolic spacetime of dimension $n+1$, $n\ge2$, satisfying \eqref{eq:R}. Let $\Sigma$ be a smooth spacelike Cauchy hypersurface, and let $K\subseteq\Sigma$ be a compact set with smooth boundary near $p\in\partial_\Sigma K$. Write $m_{\rm in}$ for the inward unit normal there.
\begin{enumerate}[label=\arabic*.]
\item If all future timelike rays are complete, in particular if $M$ is future timelike geodesically complete, and a future-inextendible null geodesic from $p$ avoids $I^+(K)$, then $\theta_{\nu-m_{\rm in}}(\partial_\Sigma K)(p)\ge0$.
\item If all past timelike rays are complete, in particular if $M$ is past timelike geodesically complete, and a past-inextendible null geodesic from $p$ avoids $I^-(K)$, then $\theta_{\nu+m_{\rm in}}(\partial_\Sigma K)(p)\le0$.
\end{enumerate}
\end{theorem}

\begin{proof}
We prove the first assertion. Let $\gamma$ be a future-inextendible null geodesic from $p$ which avoids $I^+(K)$. Since $\gamma\subset J^+(K)$, it is a future null $K$-ray. The outward normal is $m=-m_{\rm in}$. If $\theta_{\nu+m}(\partial_\Sigma K)(p)<0$, then the hypotheses of Lemma~\ref{lem:frontbound}, case (b), are satisfied, and by Proposition~\ref{prop:shortrays} there are future timelike rays of finite length, a contradiction.

For the second assertion we reverse the time orientation. The assumption \eqref{eq:R} is invariant, the future unit normal becomes $-\nu$, and the outward null normal which is future directed for the reversed orientation is $-\nu-m_{\rm in}$. By the first assertion its expansion is non-negative. The conclusion follows from the linearity of the expansion in the normal.
\end{proof}

\begin{remark}[Locality]\label{rem:locality}
Lemmas~\ref{lem:patch} and~\ref{lem:frontbound}, Proposition~\ref{prop:shortrays} and Theorem~\ref{thm:focus} have a local character at the starting point, and they hold more generally in the following respects.
\begin{enumerate}[label=(\alph*)]
\item The set $K\subseteq\Sigma$ can be just closed, instead of compact. In fact, replace $K$ with a compact subset $K'\subseteq K$ which coincides with it near the starting point. As $I^+(K')\subseteq I^+(K)$, a geodesic which avoids $I^+(K)$ avoids $I^+(K')$, and the bound \eqref{eq:frontbound} for $K'$ holds for every $y\notin I^+(K)$. The rays of Proposition~\ref{prop:shortrays} do not intersect $J^+(K)$, by the same argument by push-up.
\item The inequality \eqref{eq:R} is used only along
geodesics which start near $p$, so it is sufficient
to assume it on the causal future (respectively,
causal past) of a neighbourhood of $p$ for the
future (respectively, past) assertions.
\end{enumerate}
\end{remark}

We shall also need a global consequence for domains whose boundary is trapped at all its points.

\begin{lemma}[Compactness of a strictly trapped front]\label{lem:bounded}
Let $(M,g)$ be a globally hyperbolic spacetime of dimension $n+1$, $n\ge2$, satisfying \eqref{eq:R}. Let $K$ be a closed domain in a smooth spacelike Cauchy hypersurface $\Sigma$ with future unit normal $\nu$. Suppose that $S=\partial_\Sigma K$ is smooth and compact, and let $m$ be its outward unit normal.
\begin{enumerate}[label=\arabic*.]
\item If $\theta_{\nu+m}<0$ on $S$ and $(M,g)$ is either future timelike geodesically complete or future null geodesically complete, then $\overline{\partial J^+(K)\setminus K}$ is compact.
\item If $\theta_{\nu-m}>0$ on $S$ and $(M,g)$ is either past timelike geodesically complete or past null geodesically complete, then $\overline{\partial J^-(K)\setminus K}$ is compact.
\end{enumerate}
In particular, if $K$ is compact then the whole front $\partial J^+(K)$, respectively $\partial J^-(K)$, is compact, and every Cauchy temporal function is bounded on it.
\end{lemma}

\begin{proof}
We prove the first assertion, the second one follows by reversing the time orientation.

The set $J^+(K)$ is closed. Indeed, let $x_j\in K$, $x_j\le y_j$ and $y_j\to y$, and choose $z\gg y$. For large $j$ the points $x_j$ belong to $J^-(z)\cap\Sigma$, which is compact, so up to subsequences they converge to a point of $K$, which causally precedes $y$ since the causal relation is closed. It follows that $\partial J^+(K)=J^+(K)\setminus I^+(K)=E^+(K)$.

Suppose that $E^+(K)\setminus K$ is not relatively compact. Then there is a sequence $y_j$ in this set which escapes every compact set. By Lemma~\ref{lem:patch} and Remark~\ref{rem:locality}, each $y_j$ is reached by a null geodesic segment contained in $E^+(K)$ and starting from a point $x_j\in S$. As $S$ is compact, we can assume that $x_j\to x\in S$. The lengths of the segments with respect to a complete auxiliary Riemannian metric tend to infinity, because $y_j$ escapes every compact set. The limit curve theorem \cite[Thm.~2.51]{MinguzziCausality} gives a future-inextendible causal curve $\gamma$ which starts from $x$ and is contained in the closed set $E^+(K)$. This set is achronal, so $\gamma$ is, up to parametrization, a null geodesic. In other words, $\gamma$ is a future null $K$-ray starting from a point $x\in S$ at which the outward expansion is negative. By Proposition~\ref{prop:shortrays} and Remark~\ref{rem:locality} the geodesic $\gamma$ is incomplete, and there are incomplete future timelike rays. This contradicts both the alternative completeness assumptions.
\end{proof}

\subsection{The timelike Penrose theorem}\label{subsec:penrose}

We are ready to prove the variant of Penrose's theorem announced in the introduction.

\begin{theorem}[Timelike Penrose theorem]\label{thm:penrose}
Let $(M,g)$ be a globally hyperbolic spacetime of dimension $n+1$, $n\ge2$, satisfying \eqref{eq:R} and admitting a non-compact Cauchy hypersurface. Let $S$ be a non-empty smooth compact spacelike submanifold of codimension two without boundary, with $\theta_k(S)<0$ for every non-zero future null normal $k$. Then:
\begin{enumerate}[label=\arabic*.]
\item There is a future null $S$-ray, and every future null $S$-ray $\gamma$ has finite affine length.
\item For every such $\gamma$ and every $q\in\gamma$ there is a sequence of future timelike rays, contained in $I^-(\gamma)$ and hence disjoint from $J^+(S)$, whose starting points converge to $q$ and whose total proper times tend to zero. If $q$ is not the starting point of $\gamma$, these rays converge to the portion of $\gamma$ to the future of $q$, locally uniformly in the arclength of a complete auxiliary Riemannian metric.
\end{enumerate}
In particular, $(M,g)$ is both future timelike and future null geodesically incomplete.
\end{theorem}

\begin{proof}
The existence of a future null $S$-ray is the causal part of Penrose's theorem, and it holds for every non-empty compact set $S$ in a globally hyperbolic spacetime with non-compact Cauchy hypersurfaces \cite[Thm.~6.23]{MinguzziCausality}. We recall the reason. The set $J^+(S)$ is closed, thus $E^+(S)=\partial J^+(S)$ is a non-empty closed achronal topological hypersurface. If it were compact, then its projection to a Cauchy hypersurface $\Sigma$, along the flow of a timelike vector field, would be compact, and also open by the invariance of domain, since the projection is injective on achronal sets. So $\Sigma$ would be compact, against the assumption. Therefore $E^+(S)$ contains a sequence which escapes every compact set, and the null ray is obtained with the limit curve argument used in the proof of Lemma~\ref{lem:bounded}.

The other statements follow from Proposition~\ref{prop:shortrays} with $A=S$, case (a), as both expansions of $S$ are negative at the starting point of $\gamma$.
\end{proof}

The timelike rays in the theorem are not timelike analogues of the $S$-rays, for they do not start from $S$. They start outside $J^+(S)$, and approach the front from its chronological past. In this respect, our result is complementary to those of García-Heveling \cite[Thm.~1]{GarciaHeveling2024Radial} and Burgos, García-Heveling and Graf \cite[Thm.~3.4]{BurgosGarciaHevelingGraf2026}, which give a uniform upper bound on the lengths of all future-directed timelike curves starting from $S$. The assumption of non-compactness of the Cauchy hypersurface cannot be dropped. De Sitter spacetime is geodesically complete, has compact Cauchy hypersurfaces, and satisfies \eqref{eq:R} with $\beta=n$, but it contains future trapped surfaces in its contracting phase. In fact, in the coordinates in which the metric is $-dt^2+\cosh^2t\,(d\chi^2+\sin^2\chi\,d\Omega^2)$, the future null expansions of the sphere of constant $t$ and $\chi$ are positive multiples of $\sinh t\pm\cot\chi$, and they are both negative for $|\cot\chi|<-\sinh t$.

There is also a version of the theorem for regions which are trapped in just one direction.

\begin{corollary}[One-sided version]\label{cor:penrose-one-side}
Let $(M,g)$, $\Sigma$, $K$, $S=\partial_\Sigma K$ and $m$ be as in Lemma~\ref{lem:bounded}. Suppose that $S\ne\emptyset$, that $\theta_{\nu+m}<0$ on $S$ and that $\overline{\Sigma\setminus K}$ is non-compact. Then there is a future null $K$-ray starting from a point of $S$. Every such ray has finite affine length, and it is approximated by future timelike rays of arbitrarily small total proper time as in Theorem~\ref{thm:penrose}. In particular, $(M,g)$ is both future timelike and future null geodesically incomplete.
\end{corollary}

\begin{proof}
Let $E=\partial J^+(K)=E^+(K)$, and suppose that $L=\overline{E\setminus K}$ is compact. Let $\pi:M\to\Sigma$ be the projection along the integral curves of a complete timelike vector field. As $\Sigma$ is acausal we have $E\cap\Sigma=K$, so $\pi(E)=K\cup\pi(L)$, which is a closed subset of $\Sigma$. On the other hand, $E$ is a topological hypersurface, being an achronal boundary, and $\pi$ is injective on it, thus $\pi(E)$ is open by the invariance of domain. Since $\Sigma$ is connected, $\pi(E)=\Sigma$, so $\overline{\Sigma\setminus K}\subseteq\pi(L)$ would be compact, a contradiction.

So $E\setminus K$ is not relatively compact, and the limit curve argument in the proof of Lemma~\ref{lem:bounded} gives a future null $K$-ray starting from $S$. The other statements follow from Proposition~\ref{prop:shortrays} and Remark~\ref{rem:locality}.
\end{proof}

For the null conclusion, when $S$ is connected and separates $\Sigma$, see also \cite[Thm.~2]{GallowayLingPenrose}.

\section{Null comparison along a line}\label{sec:line}

Let $\lambda$ be a null line and put
\[
P=I^-(\lambda),\qquad F=I^+(\lambda),\qquad H^+=\partial P,\qquad H^-=\partial F.
\]
The superscripts record the direction in which the boundary is ruled. A generator is a null geodesic segment lying in the boundary. Its inextendibility below refers to the corresponding direction in $M$.

The goal of this section is to establish the following analogue of Galloway's null splitting theorem \cite{Galloway00} assuming global hyperbolicity, the lower bound \eqref{eq:R} (instead of the NCC) and timelike (instead of null) geodesic completeness.

\begin{theorem}[Null splitting under timelike completeness]\label{thm:localsplit}
Let $(M,g)$ be a globally hyperbolic spacetime of
dimension $n+1$, $n\ge2$, satisfying \eqref{eq:R}.
Suppose that all future and all past timelike rays are
complete, which holds in particular if $(M,g)$ is timelike
geodesically complete.
Let $\lambda$ be a null line in $M$. Then the connected components of $H^+$ and $H^-$
containing $\lambda$ coincide and form a smooth,
closed, achronal, totally geodesic null hypersurface.
\end{theorem}

In the proof of Bartnik's conjecture this theorem will be used under the TCC, but the more general assumption \eqref{eq:R} includes further examples. For instance, in de Sitter spacetime, regarded as the hyperboloid $\langle x,x\rangle=1$ of Minkowski spacetime, every null geodesic is a null line $\lambda$, and the hypersurface in the theorem is the cosmological horizon $\{\langle x,k\rangle=0\}$, where $k$ is the direction of $\lambda$. Here the TCC fails.

Galloway's null maximum principle \cite[Thm.~III.4]{Galloway00} would give this if the expansions of $H^\pm$ satisfied their inequalities in the sense of support hypersurfaces, with the null second fundamental forms of the supporting hypersurfaces locally
bounded from below. Without null completeness, the focusing theorem only yields these inequalities at points of second-order differentiability. They suffice, by the approach to the area theorem and to the smoothness of compact Cauchy horizons in \cite{Minguzzi15}. In the cylinder coordinates of \cite[Sect.~2.2]{Minguzzi15} the expansion of a $C^0$ null hypersurface is recovered from the absolutely continuous part of the distributional divergence of a vector field depending only on the graph function and its gradient, and the singular part has a sign. Comparison of $H^+$ with $H^-$ therefore reduces to the weak Harnack inequality for a linear equation in divergence form (Theorem~\ref{thm:mp}).

\paragraph{Generators.} Achronality of $\lambda$ implies $P\cap F=\emptyset$ and $\lambda\subset H^+\cap H^-$. Each $z\in H^-$ is the future endpoint of a past-inextendible generator in $H^-$. Indeed, take $z_j\in F$ converging to $z$ and join $z_j$ to chronologically preceding points of $\lambda$ tending to its past end. The latter can be chosen arbitrarily far down $\lambda$ by push-up. They leave compact sets since a Cauchy temporal function tends to $-\infty$ along that end. The resulting past-directed timelike curves lie in $F$
except for their endpoints on $\lambda$. The limit-curve
theorem \cite[Thm.~2.51 and Rem.~2.52]{MinguzziCausality}
gives a past-inextendible causal curve from $z$ contained
in $\overline F$. If one of its points belonged to $F$, then $z\in F$ by push-up. Thus it lies in the achronal boundary $H^-$ and is a null geodesic. The time-reversed construction gives future-inextendible generators in $H^+$. Consequently $H^+$ is an achronal $C^0$ future null hypersurface, a past horizon in the terminology of \cite[Def.~1]{Minguzzi15}, and $H^-$ is an achronal $C^0$ past null hypersurface.

\paragraph{Cylinder coordinates.} Fix $p\in M$ and a smooth Cauchy temporal function $\tau$. Let $V$ be a smooth future timelike vector field with $d\tau(V)=1$, and let $S$ be a small neighbourhood of $p$ in $\tau^{-1}(\tau(p))$ with coordinates $y=(y^1,\dots,y^n)$. Flowing along $V$ gives coordinates $(t,y)$ on a cylinder around $p$ \cite[Sect.~2.2]{Minguzzi15}, with $\partial_t=V$ and $t=\tau-\tau(p)$. Thus the levels of $t$ are open subsets of smooth spacelike Cauchy hypersurfaces. The block $(g^{ij})_{i,j=1}^n$ of the inverse metric is positive definite, since a covector annihilating the timelike vector $\partial_t$ is spacelike. After shrinking, an achronal boundary through $p$ is a graph $t=U(y)$ of a Lipschitz function over a ball $B$ \cite[Thm.~2.87(iii)]{MinguzziCausality}, with the corresponding past set below and future set above the graph. If the boundary is a $C^0$ future null hypersurface, $U$ is semiconvex \cite[Thm.~2.2]{CDGH01}, with locally bounded semiconvexity constant \cite[Prop.~4]{Minguzzi15}. By time reversal, $U$ is semiconcave if the boundary is a $C^0$ past null hypersurface. At a differentiability point the tangent plane contains the tangent of the generator, and achronality excludes timelike vectors in it, so the plane is null \cite[Prop.~5]{Minguzzi15}. A point $y_*$ is an Alexandrov point if there is a polynomial $Q$ of degree at most two with $U(y)=Q(y)+o(|y-y_*|^2)$. Alexandrov points have full measure \cite[Sect.~2.1]{Minguzzi15}.

The gradient $DU$ is of locally bounded variation, and its distributional derivative decomposes as $[\partial_i\partial_jU]=(D^2U)\,\Lg^n+\mu^s_{ij}$, where $D^2U$ is the Alexandrov Hessian and $\mu^s$ is singular with respect to Lebesgue measure \cite[Sect.~2.7]{Minguzzi15}. If $U$ is semiconvex, then $A^{ij}\mu^s_{ij}\ge0$ for every continuous positive definite field $A^{ij}$ \cite[Rem.~11]{Minguzzi15}. If $U$ is semiconcave, then $A^{ij}\mu^s_{ij}\le0$. Let
\[
G^{ij}(y,r)=g^{ij}(r,y)\sqrt{|\det g|}(r,y),\qquad f^i(y,r)=g^{i0}(r,y)\sqrt{|\det g|}(r,y),
\]
and
\[
v^i=G^{ij}(y,U)\,\partial_jU-f^i(y,U).
\]
The coefficients $G^{ij}$ and $f^i$ are smooth, moreover $G^{ij}$ is positive definite. Normalize the future null normal $k$ of the graph at its differentiability points by $g(k,\partial_t)=-1$. At an Alexandrov point $y_*$ with Taylor polynomial $Q$ the expansion is
\begin{equation}\label{eq:thetaQ}
\theta(y_*)=\frac{1}{\sqrt{|\det g|}(Q(y_*),y_*)}\,\partial_i\big[G^{ij}(y,Q)\,\partial_jQ-f^i(y,Q)\big](y_*),
\end{equation}
namely the expression \cite[Eq.~(20)]{Minguzzi15} for the expansion of a $C^2$ null hypersurface, evaluated on the second-order jet of $U$. It is intrinsic \cite[Rem.~12]{Minguzzi15}; Lemma~\ref{lem:section} below gives the form in which we use this. For a semiconvex $U$, Eqs.~(23) and~(25) of \cite{Minguzzi15} state that, as Radon measures on $B$,
\begin{equation}\label{eq:div}
[\partial_iv^i]=\sqrt{|\det g|}(U,y)\,\theta\,\Lg^n+G^{ij}(y,U)\,\mu^s_{ij}.
\end{equation}
The same identity holds for a semiconcave $U$. To see this, apply \cite{Minguzzi15} to the time-reversed spacetime, in the coordinates $(-t,y)$, where the graph function $-U$ is semiconvex. In these coordinates $g^{i0}$ changes sign, so the vector field of $-U$ is $-v$. The future null normal of the reversed orientation is $-k$, whose expansion is $-\theta$, and the singular Hessian of $-U$ is $-\mu^s$. Multiplying the resulting identity by $-1$ gives \eqref{eq:div}.

\begin{lemma}[Expansion on a spacelike section]\label{lem:section}
Let $y_*$ be an Alexandrov point of the graph function $U$ of a $C^0$ future or past null hypersurface as above, with Taylor polynomial $Q$, and let $p_*=(U(y_*),y_*)$. Let $\Sigma$ be a smooth spacelike hypersurface through $p_*$. Then $C=\{t=Q(y)\}\cap\Sigma$ is a smooth spacelike codimension-two surface near $p_*$, the vector $k(p_*)$ is normal to it, and $\theta(y_*)=\theta_{k(p_*)}(C)(p_*)$.
\end{lemma}

\begin{proof}
This is the intrinsic characterization of $\theta$ in \cite[Rem.~12]{Minguzzi15}, where a timelike hypersurface is used in place of $\Sigma$. Since we need a spacelike section, we give the computation. Let $S_Q=\{t=Q(y)\}$, $\Phi=t-Q(y)$, $X=-\nabla\Phi$, $\mathcal N=g(X,X)$ and $\varrho=\sqrt{|\det g|}$.

\emph{Tangency.} Since $DU(y_*)=DQ(y_*)$, the covector $d\Phi$ at $p_*$ is $dt-dU(y_*)$, so $X(p_*)=k(p_*)$, including the normalization $g(X,\partial_t)=-d\Phi(\partial_t)=-1$. Thus $T_{p_*}S_Q=k(p_*)^\perp$ is null. As $\Sigma$ is spacelike, $C$ is a smooth spacelike surface near $p_*$, and $X$ is normal to $C$ along $C$.

\emph{First-order nullity.} Let $y\ne y_*$ be a
differentiability point of $U$ sufficiently close
to $y_*$ and put $r=|y-y_*|$. Write
\[
\sup_{B_{2r}(y_*)}|U-Q|\le\epsilon(r)r^2,
\qquad \epsilon(r)\to0
\]
as $r\downarrow0$. Let $e$ be a unit vector and
$0<s<r$. If $U$ is semiconvex with constant $c_0$, then $U(y\pm se)\ge U(y)\pm s\,DU(y)\cdot e-c_0s^2$. Comparing with $Q$ gives $|(DU-DQ)(y)\cdot e|\le c_1s+2\epsilon(r)r^2/s$, and the choice $s=r\sqrt{\epsilon(r)+r}$ gives $DU(y)-DQ(y)=o(r)$. The semiconcave case is the same with reversed inequalities. The covector $dt-dU(y)$ is null at $(U(y),y)$. The covector $dt-dQ(y)$ differs from it by $o(r)$, at a base point $(Q(y),y)$ at distance $o(r^2)$. Hence $\mathcal N(Q(y),y)=o(r)$ on a set of full measure. As $y\mapsto\mathcal N(Q(y),y)$ is smooth and vanishes at $y_*$, its differential vanishes there, so $d\mathcal N$ vanishes on $T_{p_*}S_Q$.

\emph{The computation.} Along $S_Q$ we have $X^i=g^{ij}\partial_jQ-g^{i0}$, so the bracket in \eqref{eq:thetaQ} equals $(\varrho X^i)(Q(y),y)$. For any smooth vector field $Y$, the chain rule and the identity $\partial_t\partial_\mu\Phi=0$ give, as in the proof of \cite[Prop.~8]{Minguzzi15},
\[
\partial_i\big[(\varrho Y^i)(Q(y),y)\big]=\big[\partial_\mu(\varrho Y^\mu)-\partial_t\big(\varrho\,Y^\mu\partial_\mu\Phi\big)\big]_{t=Q(y)}.
\]
For $Y=X$ one has $X^\mu\partial_\mu\Phi=-\mathcal N$, and $\mathcal N(p_*)=0$, so \eqref{eq:thetaQ} becomes
\[
\theta(y_*)=\operatorname{div}X(p_*)+\partial_t\mathcal N(p_*).
\]
Let $l$ be the null normal of $C$ at $p_*$ with $g(k,l)=-1$, and $(e_a)$ an orthonormal basis of $T_{p_*}C$. Since $\nabla X=-\nabla^2\Phi$ is symmetric and $g(\nabla_lX,X)=\tfrac12\,l(\mathcal N)$,
\begin{align*}
\operatorname{div}X&=\sum_ag(\nabla_{e_a}X,e_a)-g(\nabla_kX,l)-g(\nabla_lX,k)\\
&=\sum_ag(\nabla_{e_a}X,e_a)-l(\mathcal N)\qquad\text{at }p_*.
\end{align*}
Moreover $g(\partial_t-l,k)=0$, so $\partial_t-l\in T_{p_*}S_Q$, and by first-order nullity $\partial_t\mathcal N=l(\mathcal N)$ at $p_*$. Therefore $\theta(y_*)=\sum_ag(\nabla_{e_a}X,e_a)$. Finally, if $\hat k$ is any null normal field of $C$ with $\hat k(p_*)=k(p_*)$, the difference $D=X-\hat k$ is normal to $C$ and vanishes at $p_*$, so $g(\nabla_{e_a}D,e_a)=e_a\,g(D,e_a)-g(D,\nabla_{e_a}e_a)=0$ there. Hence $\theta(y_*)=\theta_{k(p_*)}(C)(p_*)$.
\end{proof}

\begin{lemma}[Signs of the expansions]\label{lem:sign}
Let $(M,g)$ be a globally hyperbolic spacetime of
dimension $n+1$, $n\ge2$, satisfying \eqref{eq:R}.
Let $\lambda$ be a null line
in $M$ and put
\[
H^+=\partial I^-(\lambda),\qquad
H^-=\partial I^+(\lambda).
\]
With respect to the future null normal $k$ normalized
by $g(k,\partial_t)=-1$, the following assertions hold.
\begin{enumerate}[label=\arabic*.]
\item If all future timelike rays are complete,
then $\theta\ge0$ at every Alexandrov point of $H^+$.
\item If all past timelike rays are complete,
then $\theta\le0$ at every Alexandrov point of $H^-$.
\end{enumerate}
\end{lemma}

\begin{proof}
We prove the second assertion. The idea is to place, at the point of $H^-$ under consideration, a small compact cap $K$ which touches $H^-$ from the past side and has almost the same expansion, and then to apply the focusing theorem to $K$. Assume that all past timelike rays are
complete. In cylinder coordinates,
write $H^-=\{t=U(y)\}$ and $F=\{t>U(y)\}$ locally.
Let $y_*$ be an Alexandrov point of $U$ with Taylor
polynomial $Q$, and put $t_*=U(y_*)$ and $p_*=(t_*,y_*)$.
Let $\Sigma=\tau^{-1}(\tau(p_*))$ be the smooth spacelike
Cauchy hypersurface locally given by $t=t_*$, with future
unit normal $\nu$. Set
\[
C=\{t=Q(y)\}\cap\Sigma,\qquad a=-g(k,\nu)>0.
\]
The vector $m=k/a-\nu$ is the unit normal to $C$ in
$\Sigma$ at $p_*$ pointing towards $Q>t_*$, since
$dQ(m)=g(k,m)=a$. Suppose $\theta(y_*)>0$. By Lemma~\ref{lem:section} the expansion of $C$ with null normal $\nu+m$ is $\theta(y_*)/a>0$. For small $\delta>0$ form the compact cap in $\Sigma$
\[
K=\{y\in\overline{B_\rho(y_*)}:\ Q(y)-t_*-\delta|y-y_*|^2\ge0\}.
\]
First choose $\delta$ small enough that its inward expansion at $p_*$ is positive, by continuity in the second jet. Next choose $\rho$ small enough that $|Q-U|\le(\delta/2)|y-y_*|^2$ in the ball. Then $K$ is smooth at the contact, its inward normal there is $m$, and $U\ge t_*$ on $K$, so $K\cap F=\emptyset$. A past generator of $H^-$ from $p_*$ avoids $I^-(K)$, since the chronological future of each point of $\partial F$ is contained in $F$. This contradicts Theorem~\ref{thm:focus}(2).
The first assertion follows by time reversal, observing
that reversing the time orientation interchanges $H^+$
and $H^-$ and changes the sign of the expansion with
respect to the corresponding future null normal.
\end{proof}

The comparison principle below is the version of Galloway's null maximum principle in which the expansion inequalities are required only at the Alexandrov points. Its proof follows the argument by which \cite[Thms.~17 and 18]{Minguzzi15} derive smoothness from the area theorem.

\begin{theorem}[Null maximum principle with almost-everywhere hypotheses]\label{thm:mp}
Let $(M,g)$ be a (not necessarily globally hyperbolic) spacetime of dimension $n+1$, $n\ge2$. Consider cylinder coordinates $(t,y)\in I\times B$,
where $B\subseteq\R^n$ is a ball, $\partial_t$ is future
timelike and the level sets of $t$ are spacelike.

Let $t=U_1(y)$ be the graph of an achronal $C^0$ future
null hypersurface $S_1$ and $t=U_2(y)$ the graph of an
achronal $C^0$ past null hypersurface $S_2$.
Denote their expansions at Alexandrov points by
$\theta_1$ and $\theta_2$, respectively, with respect
to the future null normals normalized by
$g(k,\partial_t)=-1$. Suppose that
\begin{enumerate}[label=\textup{(\roman*)}]
\item $U_1\le U_2$ on $B$, with equality at some
$\bar y\in B$.
\item $\theta_1\ge0$ and $\theta_2\le0$ almost everywhere
on $B$.
\end{enumerate}
Then $U_1=U_2$ on $B$, and the common graph is a smooth
null hypersurface with vanishing expansion. If $(M,g)$
satisfies the null convergence condition, the common
hypersurface is totally geodesic.
\end{theorem}

\begin{proof}
\emph{Sub- and supersolution.} Let $v_a^i=G^{ij}(y,U_a)\partial_jU_a-f^i(y,U_a)$. By \eqref{eq:div}, hypothesis (ii) and the signs of the singular parts,
\[
[\partial_iv_1^i]\ge0,\qquad[\partial_iv_2^i]\le0\qquad\text{as measures on }B.
\]

\emph{Strong maximum principle.}
It suffices to prove the assertion on any concentric
subball $B'\Subset B$ containing $\bar y$, since such
subballs exhaust $B$. We again denote this subball by $B$. Let $w=U_2-U_1\in W^{1,\infty}(B)$, so $w\ge0$ and $w(\bar y)=0$. With $V_s=U_1+sw$ for $s \in [0,1]$,
\[
v_2^i-v_1^i=a^{ij}\partial_jw+b^iw,\qquad a^{ij}=G^{ij}(y,U_2),
\]
where
\[
b^i=\int_0^1\big(\partial_rG^{ij}(y,V_s)\,\partial_jU_1-\partial_rf^i(y,V_s)\big)\,ds .
\]
Here $a^{ij}$ is measurable, bounded and uniformly positive definite on $B$, and $b^i$ is bounded. By the previous step $\partial_i(a^{ij}\partial_jw+b^iw)\le0$ in the sense of distributions, and test functions in $C^\infty_c(B)$ suffice by density. So $w\in W^{1,2}(B)$ is a nonnegative weak supersolution of an equation of the form \cite[(8.3)]{GilbargTrudinger} with no right-hand side, for which \cite[(8.5), (8.6)]{GilbargTrudinger} hold. The inhomogeneous terms in the notation of Gilbarg--Trudinger vanish, so that $k(R)=0$ in \cite[(8.45)]{GilbargTrudinger}. If $n\ge3$, the weak Harnack inequality \cite[Thm.~8.18]{GilbargTrudinger} gives, for $1\le p<n/(n-2)$ and every ball with $B_{4R}(y)\subset B$,
\[
R^{-n/p}\,\|w\|_{L^p(B_{2R}(y))}\le C\inf_{B_R(y)}w,
\]
where $C$ depends only on $n$, $p$, $R$ and the constants in \cite[(8.5), (8.6)]{GilbargTrudinger}.
That theorem assumes only \cite[(8.5), (8.6)]{GilbargTrudinger}; the sign condition \cite[(8.8)]{GilbargTrudinger} on the lower-order terms is not needed. If $n=2$, apply it in three variables after extending $w$ constantly in an extra coordinate, $a$ by an identity block and $b$ by zero; the extension is again a nonnegative supersolution. At a point where $w$ vanishes the right-hand side vanishes, so $w=0$ near that point. The zero set of $w$ is therefore open, closed and nonempty in the connected ball, so $U_1=U_2$ on $B$.

\emph{Regularity.} The common function $U$ is semiconvex and semiconcave with locally bounded constants, hence $C^{1,1}_{\rm loc}$ \cite[Cor.~3.3.8]{CannarsaSinestrari}, as in \cite[Thm.~8]{Minguzzi15}. Therefore $\mu^s_{ij}=0$, and the two inequalities give $\theta=0$ almost everywhere. By \cite[Thm.~17]{Minguzzi15} the common hypersurface is as regular as the metric, and then $\theta\equiv0$. Under the null convergence condition, the Raychaudhuri equation \cite[Eq.~(4)]{Minguzzi15} gives $0=-\tr\sigma^2-\Ric(k,k)$, so the shear vanishes. With $\theta=0$ this means that the null second fundamental form vanishes, that is, the hypersurface is totally geodesic \cite[Sec.~II]{Galloway00}.
\end{proof}

\begin{proof}[Proof of Theorem~\ref{thm:localsplit}]
Let $z\in H^+ \cap H^-$ and use cylinder coordinates around $z$. Both $H^+$ and $H^-$ are graphs, of $U_1$ and $U_2$, over a common ball centred at the base point of $z$. Points with $t<U_1(y)$ lie in $P$ and points with $t>U_2(y)$ lie in $F$, so $P\cap F=\emptyset$ gives $U_1\le U_2$, with equality at $z\in H^+\cap H^-$. By Lemma~\ref{lem:sign} and the full measure of Alexandrov points, hypothesis (ii) of Theorem~\ref{thm:mp} holds. The assumption \eqref{eq:R} implies the null convergence condition by continuity. Theorem~\ref{thm:mp} therefore implies that $H^+$
and $H^-$ coincide in a neighbourhood of $z$
and form a smooth, totally geodesic null hypersurface
there.

Since $z\in H^+\cap H^-$ was arbitrary, the intersection
$H^+\cap H^-$ is relatively open in both $H^+$ and $H^-$.
It is also relatively closed in both, since $H^\pm$
are closed in $M$.
Let $H^\pm_\lambda$ denote the connected components
of $H^\pm$ containing $\lambda$.
As $\lambda\subseteq H^+\cap H^-$, connectedness gives
\[
H^+_\lambda\subseteq H^-,
\qquad
H^-_\lambda\subseteq H^+.
\]
By maximality of connected components, we conclude
that $H^+_\lambda=H^-_\lambda$.
The common component is closed in $M$, since connected
components of closed sets are closed, and achronal
as a subset of $H^+$.
\end{proof}

\section{An early cut of the future horizon}\label{sec:cut}

We return to the proof of Theorem~\ref{thm:main} in
dimension $n+1$, $n\ge2$. Fix a smooth compact spacelike
Cauchy hypersurface $S$ and suppose, towards a contradiction,
that its cosmological developments satisfy
$U^+\cap U^-=\emptyset$. Write $N^+=\partial U^+$. By Theorem~\ref{thm:minguzzi}, each of $U^+$ and $U^-$ meets every Cauchy hypersurface, and $N^+$ is an achronal boundary ruled by future-inextendible null geodesics. For an open past set $P$, we shall use
\[
I^-(\overline P)\subseteq P,\qquad
J^-(P)\subseteq P.
\]
The first inclusion follows from openness of the
chronological relation. For the second, if $x\le y$
with $y\in P$, choose $z\in P$ with $y\ll z$ by
openness of $P$. Then $x\ll z$ by push-up, whence
$x\in P$.

\begin{lemma}[Propagation on an achronal boundary]
\label{lem:prop}
Let $(M,g)$ be a globally hyperbolic, timelike
geodesically complete spacetime of dimension $n+1$,
$n\ge2$, satisfying \eqref{eq:R}.
Let $P\subseteq M$ be an open past set and suppose
that a connected component $D$ of $\partial P$
contains a null line $\lambda$.

Then $D$ coincides with the common connected component
of $\partial I^-(\lambda)$ and $\partial I^+(\lambda)$
containing $\lambda$. In particular, $D$ is a smooth,
closed, achronal, totally geodesic null hypersurface.
\end{lemma}

\begin{proof}
By Theorem~\ref{thm:localsplit}, the connected components
of $\partial I^-(\lambda)$ and $\partial I^+(\lambda)$
containing $\lambda$ coincide. Denote their common
value by $H$.

Since $P$ is an open past set and
$\lambda\subseteq\partial P$, we have
\[
I^-(\lambda)\subseteq P,\qquad
I^+(\lambda)\cap P=\emptyset.
\]
Consequently,
\[
H\subseteq
\overline{I^-(\lambda)}\cap\overline{I^+(\lambda)}
\subseteq\partial P.
\]
As $H$ is connected and contains $\lambda$, it follows
that $H\subseteq D$. Moreover, $H$ is closed in $M$
by Theorem~\ref{thm:localsplit}.

We claim that $H$ is relatively open in $D$. Indeed,
near each point of $H$, both $H$ and $\partial P$
are continuous graphs over a common spacelike slice
along the same timelike flow
\cite[Thm.~2.87(iii)]{MinguzziCausality}.
The inclusion $H\subseteq\partial P$ forces these
graphs to agree locally. Thus $H$ is both relatively
open and closed in $D$, and connectedness gives $H=D$.
\end{proof}

\begin{lemma}[The early cut]\label{lem:cut}
Let $(M,g)$ satisfy the hypotheses of
Theorem~\ref{thm:main} with $n\ge2$, and suppose that
$U^+\cap U^-=\emptyset$. Fix a smooth Cauchy temporal
function $\tau:M\to\R$ onto $\R$ and write
$\Sigma_t=\tau^{-1}(t)$.

For every sufficiently negative $T$, the compact
spacelike Cauchy hypersurface $\Sigma=\Sigma_T$
has the following property.

For every connected component $A$ of $\Sigma\cap U^+$,
the closure $\overline A$ is a compact smooth domain
in $\Sigma$ whose boundary is a nonempty finite union
of connected closed smooth two-sided hypersurfaces
$C_i\subseteq\Sigma$. If $m$ denotes the unit normal
to $C_i$ pointing into $A$ and $\nu$ the future unit
normal to $\Sigma$, then
\[
\theta_{\nu+m}(C_i)=0.
\]
Moreover, $b^+$ is finite on $A$ and tends to $+\infty$
at $\partial_\Sigma A$.
\end{lemma}

\begin{proof}
Since $N^+$ is a closed topological hypersurface,
its connected components are closed in $M$ and
relatively open in $N^+$. Consequently only finitely many components meet the compact set $N^+\cap\Sigma_0$. Every component meeting a negative level meets $\Sigma_0$ too, by following a future generator. If $D$ is one of these components and contains points $p_j$ with $\tau(p_j)\to-\infty$, follow future generators in $D$ from $p_j$ through $q_j\in D\cap\Sigma_0$. A subsequence of $q_j$ converges in the closed subset $D\cap\Sigma_0$ of the compact slice. Center the curves at $q_j$ and parametrize by complete auxiliary Riemannian arclength. Their past lengths down to $p_j$ tend to infinity by properness of the auxiliary distance, and their future lengths are infinite. The limit curve theorem now gives a two-sided inextendible causal curve in the closed achronal set $D$, hence a null line. This proves directly the part of \cite[Thm.~8.2]{MinguzziWall} needed here. Choose $T_0<0$ below the lower bounds of $\tau$ on the
finitely many components meeting $\Sigma_0$ that contain
no null line. Then, for every $T<T_0$, each component
of $N^+$ meeting $\Sigma_T$ contains a null line and is
therefore smooth and totally geodesic by
Lemma~\ref{lem:prop}.

Fix any such $T$ and put $\Sigma=\Sigma_T$. The intersection $N^+\cap\Sigma$ is transverse since its ambient null hypersurface has a null tangent and $\Sigma$ is spacelike. Thus the intersection is a compact smooth hypersurface of $\Sigma$.

Fix a connected component $A$ of $\Sigma\cap U^+$.
Since $\Sigma\cap U^+$ is open in $\Sigma$, so is $A$. It is proper, since $\Sigma$ also meets $U^-$. The slice is connected, so $\partial_\Sigma A\ne\emptyset$. A boundary point lies in $N^+$ because a point in $U^+\cap\Sigma$ has a connected relative neighbourhood there. Near a point of $\partial_\Sigma A$, take flow
coordinates $(t,y)$ for a future timelike vector field
in which $\Sigma=\{t=0\}$, $N^+=\{t=u(y)\}$ and
$U^+=\{t<u(y)\}$. Transversality gives $du\ne0$
at the point. By the submersion theorem, after a
change of spatial coordinates and shrinking the
neighbourhood, we may assume that $u(y)=y^n$ on
a coordinate ball.

Thus $U^+\cap\Sigma$ is locally the connected
half-ball $\{y^n>0\}$. Since this half-ball meets $A$,
it is contained in $A$. Consequently $\overline A$
is a compact smooth domain in $\Sigma$ and
$\partial_\Sigma A$ is relatively open and closed
in $N^+\cap\Sigma$. A compact manifold has finitely many components, and the distinguished side gives a global unit normal $m$ on each boundary component pointing into $A$. The tubular neighbourhood theorem now supplies mutually disjoint normal collars of these components in $\Sigma$.

To identify the null normal, set $\rho=t-u(y)$. At the cut, $d\rho(\nu)>0$ since $\nu$ is future timelike and $\rho$ increases to the future across $N^+$. Also $d\rho(m)<0$. The future null normal $-\nabla\rho$ thus has positive scalar product with $m$, so it is a positive multiple of $\nu+m$. Since the connected component of $N^+$ through the
cut point is totally geodesic, the expansion along
this null normal vanishes. The boundary behaviour of $b^+$ follows from its extended-real continuity and $N^+\cap U^+=\emptyset$.
\end{proof}

\section{Deforming the marginal cuts}\label{sec:deform}

We first prove a local deformation lemma for marginal
cuts. Recall that, with the conventions of
Section~\ref{subsection: notation conventions},
\[
\theta_{\nu+m}(C)=H_m+\tr_{TC}k,
\]
where $k$ is the second fundamental form of $\Sigma$
and $H_m$ is the scalar mean curvature of $C$ in
$\Sigma$ with respect to $m$.

\begin{lemma}[Deformation of a marginal cut]
\label{lem:deform}
Let $(M,g)$ be a (not necessarily globally hyperbolic)
spacetime of dimension $n+1$, $n\ge2$. Let $\Sigma$
be a smooth spacelike hypersurface with future unit
normal $\nu$, and let $A\subseteq\Sigma$ be an open
set with smooth boundary near a compact connected
component $C$ of $\partial_\Sigma A$.

Let $m$ be the unit normal to $C$ in $\Sigma$
pointing into $A$ and suppose that
\[
\theta_{\nu+m}(C)=0.
\]
Then at least one of the following holds.
\begin{enumerate}[label=\arabic*.]
\item There exists a $C^3$ collar
$\Psi:[0,s_*]\times C\to\Sigma$, with $\Psi_0$
the inclusion and $C_s=\Psi_s(C)\subseteq A$ for
$s>0$. Its leaves admit unit normals $m_s$ continuing
$m$ such that
\[
\partial_s\Psi=hm_s,\qquad h\ge h_0>0,\qquad
\theta_{\nu+m_s}(C_s)\le0
\]
for every $s\in[0,s_*]$.

\item There exists a sequence of smooth positive
functions $f_j$ on $C$ converging to zero in $C^2(C)$
such that their normal graphs $C_{f_j}$ lie in $A$
and satisfy
\[
\theta_{\nu+m_{f_j}}(C_{f_j})>0
\]
everywhere, where $m_{f_j}$ is the unit normal
continuing $m$.
\end{enumerate}
\end{lemma}

\begin{proof}
Fix $0<\alpha<1$ and an integer $r\ge5$. Consider
normal tubular coordinates
\[
T(x,t)=\exp^\Sigma_x(tm(x)),
\qquad (x,t)\in C\times(-\varepsilon,\varepsilon),
\]
where $\varepsilon>0$ is sufficiently small that
$T(x,t)\in A$ for all $x\in C$ and $0<t<\varepsilon$.
For $f\in C^{r+2,\alpha}(C)$ sufficiently small, put
$C_f=\{T(x,f(x)):x\in C\}$ and denote by $m_f$ its
unit normal pointing towards increasing $t$. For $f$ small, the
expansion of $C_f$ pulled back to $C$ defines a smooth
map $\Theta:C^{r+2,\alpha}(C)\to C^{r,\alpha}(C)$
locally near $0$, with $\Theta(0)=0$. Its derivative
$L=D\Theta(0)$ is the stability operator in direction
$m$ \cite[Def.~3.1, (3.5), Lem.~3.2]{AMS08}.
Explicitly, with $B(X,Y)=\langle\nabla^\Sigma_Xm,Y\rangle$
and $\Delta_C=\operatorname{div}_C\nabla^C$, one has
\[
Lv=-\Delta_Cv+2k(m,\nabla^Cv)
+\big(\tr_{TC}(\nabla^\Sigma_m k)-|B|^2
-\Ric_\Sigma(m,m)\big)v.
\]
Indeed the mean-curvature variation gives the Laplacian,
$|B|^2$ and Ricci terms. Differentiating
$\tr_{TC}k=\tr_\Sigma k-k(m,m)$ gives the other two
terms since the normal derivative in a variation of
speed $v$ is $-\nabla^Cv$. This also verifies the
leading sign and applies in every dimension considered
here.

On the closed connected $C$, $L$ and its formal adjoint
$L^*$ have the same real principal eigenvalue $\lambda$
(the eigenvalue of smallest real part), each with
one-dimensional eigenspace spanned by a positive smooth
function, say $\phi$ and $\phi^*$ respectively
\cite[Lem.~4.1]{AMS08}. If $\lambda\ne0$, use
$f(s)=s\phi$. Uniformly on $C$,
$\Theta(f(s))=s\lambda\phi+O(s^2)$. Thus positive
$\lambda$ gives the positive graphs and negative
$\lambda$ a foliation with negative expansion on its
interior leaves.

For $\lambda=0$ we give the constant-expansion foliation
argument of Galloway and Ling
\cite[Lem.~1 and its proof in the appendix]{GallowayLingPenrose}.
Consider
\[
(f,c)\longmapsto\Big(\Theta(f)-c,\
\int_C f\phi^*\,dA_C\Big).
\]
At the origin its derivative is an isomorphism. Indeed,
solving $Lv-d=w$ first forces
$d=-\int_C w\phi^*\,dA_C/\int_C\phi^*\,dA_C$.
With this choice the elliptic Fredholm alternative
solves $Lv=w+d$. Its solutions differ by multiples of
$\phi$ and the prescribed integral fixes that multiple
since $\int_C\phi\phi^*\,dA_C>0$. The range and kernel
description can equivalently be read from
\cite[Lem.~4.3]{AMS08}, with Schauder regularity in the
indicated spaces. The inverse function theorem therefore
gives smooth maps $s\mapsto f(s)$ and $s\mapsto c(s)$,
defined for $s$ sufficiently close to zero, with
$f(0)=0$, $c(0)=0$ and
\[
\Theta(f(s))=c(s),\qquad
\int_C f(s)\phi^*\,dA_C
=s\int_C\phi\phi^*\,dA_C.
\]
Differentiation at zero yields $c'(0)=0$ and
$f'(0)=\phi$. Consequently $\partial_s f(s)>0$ on a
short common interval. Each graph is smooth by elliptic
regularity. If $c(s)>0$ for a sequence $s\downarrow0$,
we have the positive graphs. Otherwise $c(s)\le0$ on
a short inward collar.

In either case producing a foliation with nonpositive
expansion, define $\sigma$ by
$\sigma\big(T(x,f(s)(x))\big)=s$. The transverse
graphs give a well-defined submersion $\sigma$ on the
collar. Flow from $C$ along
$\nabla^\Sigma\sigma/|\nabla^\Sigma\sigma|^2$.
This reparametrizes the same leaves at normal speed
$h=1/|\nabla^\Sigma\sigma|$, bounded below by a positive
constant on the compact collar. The regularity choice
above gives at least $C^3$ dependence of both the
parametrization and $h$.
\end{proof}

\begin{proposition}[Existence of a collar of nonpositive
expansion]\label{prop:collar}
Let $(M,g)$, $U^\pm$ and $\Sigma=\Sigma_T$ be as in
Lemma~\ref{lem:cut}, and let $A$ be a connected component
of $\Sigma\cap U^+$.

Then at least one connected component of
$\partial_\Sigma A$ admits a collar as in
alternative~1 of Lemma~\ref{lem:deform}.
\end{proposition}

\begin{proof}
Suppose that no component of $\partial_\Sigma A$
admits such a collar. By Lemma~\ref{lem:deform},
alternative~2 holds at every boundary component.

Choose one positive normal graph over each boundary
component in the mutually disjoint normal tubes
provided by Lemma~\ref{lem:cut}. Removing from $A$
the open boundary collars up to these graphs gives
a compact smooth domain $K\subseteq A$. The graphs
can be chosen sufficiently close to the original
boundary to retain a fixed point of $A$ in the
interior of $K$. Moreover, $K$ is connected, being
the image of $\overline A$ under the continuous
retraction given in each normal tube by
\[
(x,t)\longmapsto(x,\max\{t,f_i(x)\})
\]
and by the identity elsewhere.

The continuing unit normal on each graph points
into $K$. Thus, writing $m_{\rm out}$ for the outward
unit normal to $\partial_\Sigma K$, we have
\[
\theta_{\nu-m_{\rm out}}(\partial_\Sigma K)>0.
\]
By Lemma~\ref{lem:bounded}(2), $\tau$ is bounded
below on $\partial J^-(K)$. Hence, for some $t<T$,
\[
\Sigma_t\cap\partial J^-(K)=\emptyset.
\]
On the other hand, $\Sigma_t$ meets $I^-(K)$,
as is seen by following a past-inextendible timelike
curve from a point of $K$. Since $\Sigma_t$ is
connected, it follows that
\[
\Sigma_t\subseteq J^-(K)\subseteq U^+.
\]
This contradicts the fact that $\Sigma_t$ also
meets $U^-$ by Theorem~\ref{thm:minguzzi}(1).
\end{proof}

\section{The lifted collar and its calibrated null normal}\label{sec:bend}

We now show that the collar obtained in
Proposition~\ref{prop:collar} is incompatible with the
existence of future-complete calibrated timelike rays
in $U^+$. The argument takes place in the product
spacetime
\[
(\tM,\tg)=(M\times\R,g+dz^2),
\]
equipped with the time orientation induced by $M$.
We identify vector fields on $M$ with their horizontal
lifts to $\tM$ and denote the Levi-Civita connection
of $\tg$ by $\widetilde\nabla$.

\begin{lemma}[Strictly negative expansion of the lifted
collar]\label{lem:bend}
Let $(M,g)$ be a (not necessarily globally hyperbolic)
spacetime of dimension $n+1$, $n\ge2$, and let $\Sigma$
be a smooth spacelike hypersurface with future unit
normal $\nu$.

Let $C\subseteq\Sigma$ be a nonempty compact smooth
hypersurface without boundary and let
$\Psi:[0,s_*]\times C\to\Sigma$ be a $C^3$ embedding
with $\Psi_0$ the inclusion. Write $C_s=\Psi_s(C)$
and suppose that
\[
\partial_s\Psi=hm_s,\qquad h\ge h_0>0,\qquad
\theta_{\nu+m_s}(C_s)\le0
\]
for every $s\in[0,s_*]$, where $m_s$ is the unit
normal to $C_s$ in $\Sigma$ pointing towards
increasing $s$.

Then, for every $s_1\in(0,s_*)$ and every $R>0$,
there exists a smooth function
$z:[0,s_*]\to\R$ satisfying
\[
z'(s)<0,\qquad z(s_*)=0,\qquad z(s_1)>R,
\]
such that the lifted collar
\[
\mathcal S=
\{(\Psi(s,x),z(s)):s\in[0,s_*],\ x\in C\}
\]
is a compact spacelike codimension-two submanifold
of $(\tM,\tg)$ with boundary
\[
(C_{s_*}\times\{0\})\cup(C\times\{Z\}),
\]
where $Z=z(0)$. Its future null normal $K$ determined by
$\tg(K,\nu)=-1$ and $dz(K)>0$ satisfies
$\theta_K(\mathcal S)<0$ everywhere.
\end{lemma}

\begin{proof}
Write
\[
\theta_s=\theta_{\nu+m_s}(C_s)
=\tr_{TC_s}k+H_s,
\]
where $k$ is the second fundamental form of $\Sigma$
and $H_s$ is the scalar mean curvature of $C_s$
with respect to $m_s$. We construct the profile through
its inverse $s=s(z)$. Primes on $s$ denote
differentiation with respect to $z$, and a dot
denotes differentiation of $h(s,x)$ with respect
to $s$ at fixed $x$. We take the solution of $s'=-ae^{Ds}$ with $s(0)=s_*$, where the constants $D>0$ and $a>0$ will be chosen below, in this order. Inverting this relation gives
\begin{equation}\label{eq:bend}
z(s)=\frac{e^{-Ds}-e^{-Ds_*}}{aD},\qquad Z=z(0),\qquad s''=D(s')^2.
\end{equation}
Parametrize $\mathcal S$ by $(x,z)\mapsto(\Psi(s(z),x),z)$ for $0\le z\le Z$. Its tangent space is the orthogonal sum of $TC_s$ and the span of $Y=hs'm_s+\partial_z$. Consequently $\mathcal S$ is a compact spacelike embedded submanifold of codimension two. Set $\mu=(1+h^2(s')^2)^{-1/2}$. The unit spacelike normal to $\mathcal S$ in $\Sigma\times\R$ with positive vertical component is $\mu(m_s-hs'\partial_z)$. Thus
\[
K=\nu+\mu(m_s-hs'\partial_z).
\]
To compute the trace defining $\theta_K$, first trace over $TC_s$. The coefficients differentiated in $K$ multiply normals to $TC_s$, so this contribution is $\tr_{TC_s}k+\mu H_s$. The remaining unit tangent is $\mu Y$. Its contribution to the trace is $-\mu^2\tg(K,\widetilde\nabla_YY)$. At fixed $x$, the horizontal part of the acceleration is
\[
\big(hs''+\dot h(s')^2\big)m_s+h(s')^2\nabla_{\partial_s\Psi}m_s,
\]
and the vertical part vanishes. The last covariant derivative is orthogonal to $m_s$ and has inner product $-hk(m_s,m_s)$ with $\nu$. Adding the two contributions gives the exact identity
\begin{equation}\label{eq:thetaK}
\theta_K=\theta_s+(\mu-1)H_s+\mu^2h^2(s')^2k(m_s,m_s)-\mu^3\big(hs''+\dot h(s')^2\big).
\end{equation}
Define
\[
\mathsf B=\max_{[0,s_*]\times C}\Big(\tfrac12h^2|H_s|+h^2|k(m_s,m_s)|+|\dot h|\Big).
\]
Since $1-\mu\le h^2(s')^2/2$ and $\theta_s\le0$, \eqref{eq:thetaK} yields $\theta_K\le(s')^2(\mathsf B-Dh\mu^3)$. Take $D\ge2^{3/2}(\mathsf B+1)/h_0$ and then $a\le e^{-Ds_*}/\max h$. The latter ensures $|hs'|\le1$. Hence $Dh\mu^3\ge\mathsf B+1$, and $\theta_K\le-(s')^2<0$. With $D$ fixed, \eqref{eq:bend} shows that $z(s_1)\to+\infty$ as $a\downarrow0$. Decreasing $a$ further if necessary, we may therefore
ensure that $z(s_1)>R$ while preserving the strict
negativity of the expansion.
\end{proof}

\begin{figure}[!t]
\centering
\includegraphics[scale=1]{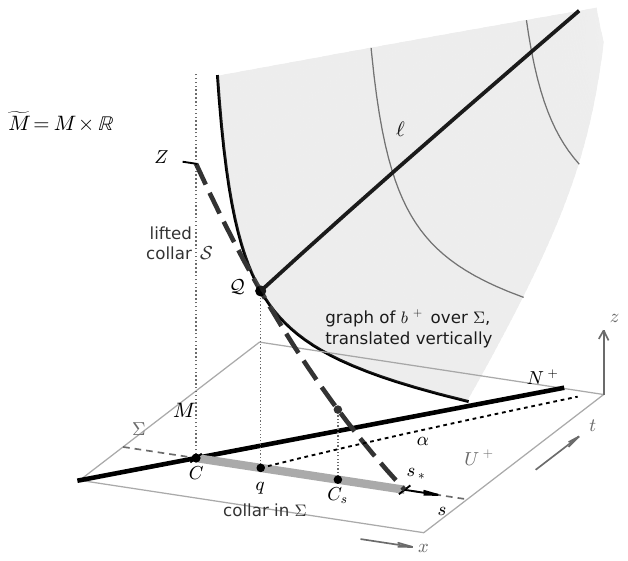}
\caption{The lifted collar and the interior contact.
Each leaf $C_s$ is represented by a point. The lifted
collar $\mathcal S$ runs from height $Z$ over the cut
$C=C_0$ to height zero over $C_{s_*}$. A vertical
translate of the graph of $b^+$ touches $\mathcal S$
from above at an interior point $\mathcal Q=(q,z_q)$.
The divergence of $b^+$ at the cut excludes contact
at the upper boundary, while the sufficiently large
height of an intermediate leaf excludes contact at
the lower boundary. The lift $\ell$ of a calibrated
timelike ray $\alpha$ from $q$ lies on the translated
graph and is a future-complete null geodesic of $\tM$.}
\label{fig:contact}
\end{figure}

\begin{lemma}[Obstruction to an inward collar]
\label{lem:contact}
Let $(M,g)$ be a future timelike geodesically complete
spacetime of dimension $n+1$, $n\ge2$, satisfying the
timelike convergence condition and admitting a smooth
compact spacelike Cauchy hypersurface $S$.
Let $U^+$ be its future cosmological development.

Then no smooth spacelike hypersurface $\Sigma$
admits a collar as in Lemma~\ref{lem:bend} satisfying
\[
C_0\subseteq\partial U^+,\qquad
C_s\subseteq U^+\quad\text{for }0<s\le s_*.
\]
\end{lemma}

\begin{proof}
Suppose such a collar exists. Fix $0<s_1<s_*$ and put
\[
\beta_0=\min_{C_{s_*}}b^+,\qquad
\beta_1=\max_{C_{s_1}}b^+.
\]
Both numbers are finite. Apply Lemma~\ref{lem:bend}
with $R>\max\{0,\beta_1-\beta_0\}$ to obtain the
lifted collar $\mathcal S$. The continuous function
$u(y,w)=b^+(y)-w$ equals $+\infty$ on the upper
boundary and has minimum $\beta_0$ on the lower
boundary. Since $\beta_1-z(s_1)<\beta_0$, every
minimizer $\mathcal Q=(q,z_q)$ of $u|_{\mathcal S}$
is interior and satisfies $q\in U^+$
(Figure~\ref{fig:contact}).

By \cite[Prop.~5.6 and Thm.~5.12(i)]{MinguzziWall},
there is a future-complete timelike ray $\alpha$
with $\alpha(0)=q$, parametrized by proper time and
$b^+$-calibrated. The lifted ray from
Lemma~\ref{lem:lift} satisfies
\begin{equation}\label{eq:avoid}
\ell(t)=(\alpha(t),z_q+t)
\in\widetilde J^+(\mathcal S)
\setminus\widetilde I^+(\mathcal S)
\qquad(t\ge0),
\end{equation}
where tildes indicate the causal relations of the
product. To see the avoidance directly, suppose some
$(y,w)\in\mathcal S$ chronologically precedes $\ell(t)$.
Its timelike connecting curve projects to a timelike
curve in $M$ of proper time strictly greater than
$|z_q+t-w|$, by integration of
$\sqrt{-g(\dot y,\dot y)}>|\dot z|$ in the product.
In particular $y\in U^+$, since $U^+$ is a past set.
Calibration and the inequality
$b^+(y)+d(y,\alpha(t))\le b^+(\alpha(t))$ give
\[
b^+(q)+t=b^+(\alpha(t))
\ge b^+(y)+d(y,\alpha(t))
>b^+(y)+z_q+t-w.
\]
This contradicts minimality at $\mathcal Q$. The
product connection and the unit speed of $\alpha$
show that $\ell$ is an affinely parametrized null
geodesic defined on all of $[0,\infty)$.

Let $\mathcal P$ be an open patch of the interior
of $\mathcal S$ containing $\mathcal Q$ and put
$L=\dot\ell(0)$. To check orthogonality, write $W$
for the orthogonal projection of $L$ to the
positive-definite space $T_{\mathcal Q}\mathcal P$.
If $W\ne0$, $L-W$ is future timelike, since
$\tg(L-W,L-W)=-|W|^2$ and $\tg(W,\nu)=0$.
Take a curve $c$ in $\mathcal P$ with
$c(0)=\mathcal Q$ and $c'(0)=W$. In a convex normal
neighbourhood of $\mathcal Q$ the initial displacement
$t^{-1}\exp^{-1}_{c(t)}(\ell(t))$ tends in local
coordinates to $L-W$. Thus $c(t)\ll\ell(t)$ for
small $t>0$, contradicting \eqref{eq:avoid}.
This variation is available because $\mathcal Q$
is interior to $\mathcal S$. Consequently $L$ is
normal to $\mathcal P$. Since $dz(L)=1$, it is a
positive multiple of the specific normal
$K(\mathcal Q)$ for which \eqref{eq:thetaK} was proved.

Finally, $\tg$ satisfies the null convergence condition. Indeed, for a null
vector $(v,c)$ one has $g(v,v)=-c^2$ and
$\Ric_{\tg}((v,c),(v,c))=\Ric_g(v,v)\ge0$
by timelike convergence and continuity. It is here that we use the full TCC. Parametrize
the same geodesic with initial tangent $K(\mathcal Q)$.
The twist-free Raychaudhuri inequality before its
first focal point is $\theta'\le-\theta^2/n$, where
$n=\dim\mathcal P$ and
$\theta(0)=\theta_K(\mathcal Q)<0$. A first focal
point therefore occurs at an affine parameter at
most $n/|\theta_K(\mathcal Q)|$, see
\cite[Prop.~6.13 and Thm.~6.16]{MinguzziCausality}.
The specific generator exists beyond this parameter
by completeness of $\alpha$. Here a focal point is
the image of a normal vector at which the normal
exponential map of $\mathcal P$ is singular. Beyond
the first such point a timelike curve from
$\mathcal P$ reaches the geodesic
\cite[Thm.~6.16(a)]{MinguzziCausality},
contradicting \eqref{eq:avoid}.
\end{proof}

We can now prove Bartnik's conjecture, which we restate for the reader's convenience.

\begin{theorem}[Bartnik's cosmological splitting conjecture]\label{thm:main}
Let $(M,g)$ be a smooth, connected, time-oriented, globally hyperbolic spacetime of dimension $n+1$, $n\ge1$, with a compact Cauchy hypersurface. Suppose all timelike geodesics are complete in both time directions and
\[
\Ric(v,v)\ge0\quad\text{for every timelike vector } v.
\]
Then $(M,g)$ is isometric to $(\R\times S,-dt^2+h)$ for a compact connected Riemannian manifold $(S,h)$ with $\Ric_h\ge0$.
\end{theorem}

\begin{proof}
For $n\ge2$, disjointness of $U^+$ and $U^-$ produces the nonpositive collar of Proposition~\ref{prop:collar}, contrary to Lemma~\ref{lem:contact}. Hence the two domains intersect, and the splitting criterion of Theorem~\ref{thm:minguzzi} applies. In dimension two, timelike convergence is equivalent to nonpositivity of the Gaussian curvature, since $\Ric=K_gg$. Ehrlich and Galloway's Corollary~4 \cite[p.~306]{EhrlichGalloway} then gives a timelike line, which is complete under the hypotheses. The Lorentzian splitting theorem finishes this case as well.
\end{proof}

\section{A timelike Hawking--Penrose theorem}\label{sec:HP}

The Hawking--Penrose theorem \cite{HawkingPenrose}, in the formulation of \cite[Thm.~6.44]{MinguzziCausality}, states that a chronological spacetime which satisfies the timelike convergence condition and the causal genericity condition has an incomplete causal geodesic, provided that it contains a compact achronal set without edge, or a trapped surface, or a point whose light cone reconverges. In this section we show that, if chronology is strengthened to global hyperbolicity, then the genericity condition can be dropped and the incomplete geodesic can be taken timelike, the only exceptions being the products of Theorem~\ref{thm:main}.

The proof distinguishes two cases. If the Cauchy hypersurfaces are compact we use the splitting theorem, in the form of Corollary~\ref{cor:HP}. If they are non-compact we use the results of Section~\ref{sec:focus}. For the third alternative we need the following lemma, in which the condition on the light cone is reduced to the presence of a trapped boundary patch.

Given a point $p$ and a null geodesic starting from $p$, we denote by $\theta$ the expansion along it of the congruence of null geodesics issued from $p$. It is defined before the first point conjugate to $p$, it is positive near $p$ for $n\ge2$, and it tends to $-\infty$ at the first conjugate point, if there is one. If $\theta$ becomes negative along every future-directed null geodesic from $p$, we say that the future light cone of $p$ \emph{reconverges}, and similarly for the past.

\begin{lemma}[Reconverging light cones]\label{lem:cone}
Let $(M,g)$ be a globally hyperbolic spacetime of dimension $n+1$, $n\ge2$, satisfying \eqref{eq:R} and admitting a non-compact Cauchy hypersurface. If the future light cone of some point $p$ reconverges, then $(M,g)$ is both future timelike and future null geodesically incomplete. The time-dual statement holds as well.
\end{lemma}

\begin{proof}
By the causal part of Penrose's theorem \cite[Thm.~6.23]{MinguzziCausality}, recalled in the proof of Theorem~\ref{thm:penrose}, there is a future null ray $\gamma$ which starts from $p$ and is contained in $E^+(\{p\})$. It has no point conjugate to $p$, since beyond such a point it would enter $I^+(p)$. By assumption there is a point $q\in\gamma$, $q\ne p$, at which $\theta<0$.

As $q$ is not conjugate to $p$ along $\gamma$, the exponential map of $p$, restricted to the future null cone of $T_pM$, is an immersion near the vector corresponding to $q$. The image of a small neighbourhood of this vector is a smooth null hypersurface $N\subset J^+(p)$ which contains $q$, is tangent to $\gamma$ there, and has expansion $\theta<0$ at $q$. Let $\Sigma$ be a smooth spacelike Cauchy hypersurface through $q$. Near $q$ we can write $N=\{\rho=0\}$, where $d\rho\ne0$ and $\rho$ increases in the future direction. Let $K\subset\Sigma$ be the intersection of $\{\rho\ge0\}$ with a small closed ball of $\Sigma$ centred at $q$. This is a compact set, with smooth boundary $N\cap\Sigma$ near $q$. Each of its points is on $N$ or slightly to the future of $N$, along the integral curves of a timelike vector field, therefore $K\subset J^+(p)$.

We check that $\gamma$ is outward directed. The vector $\dot\gamma$ at $q$ is future directed and orthogonal to $N$, so it is a positive multiple of $-\nabla\rho$. Let $m$ be the unit normal of $N\cap\Sigma$ in $\Sigma$ pointing outside $K$. As $\rho$ decreases in that direction, $g(-\nabla\rho,m)=-d\rho(m)>0$. Thus $\dot\gamma$ is a positive multiple of $\nu+m$, and we obtain $\theta_{\nu+m}(\partial_\Sigma K)(q)<0$.

Finally, the portion of $\gamma$ after $q$ starts from a point of $K$, and it does not enter $I^+(K)$, for $I^+(K)\subseteq I^+(p)$ by push-up while $\gamma\subset E^+(\{p\})$. So it is a future null $K$-ray which starts from the point $q$, where the outward expansion is negative. The hypotheses of Proposition~\ref{prop:shortrays} are satisfied in case (b), with $q$ in place of $p$, and we conclude that there are incomplete null and timelike rays. The time-dual statement follows by reversing the time orientation.
\end{proof}

We recall that the timelike genericity condition requires that every inextendible timelike geodesic has a point at which $R(\cdot,\dot\gamma)\dot\gamma\ne0$.

\begin{theorem}[Timelike Hawking--Penrose theorem]\label{thm:HP}
Let $(M,g)$ be a globally hyperbolic spacetime of dimension $n+1$, $n\ge2$, satisfying the timelike convergence condition. Suppose that at least one of the following conditions holds.
\begin{enumerate}[label=\textup{(\roman*)}]
\item $M$ contains a non-empty compact achronal set without edge.
\item $M$ contains a non-empty smooth compact spacelike submanifold $S$ of codimension two without boundary, such that $\theta_k(S)<0$ for every non-zero future null normal $k$.
\item The future light cone, or the past light cone, of some point $p$ reconverges.
\end{enumerate}
Then either $(M,g)$ is timelike geodesically incomplete, or it is isometric to $(\R\times\Sigma,-dt^2+h)$ for a compact connected Riemannian manifold $(\Sigma,h)$ with $\Ric_h\ge0$. Moreover, the second alternative is excluded in each of the following cases: if \textup{(ii)} holds; if the timelike genericity condition holds; if \textup{(iii)} holds and the fundamental group of $M$ is infinite.
\end{theorem}

\begin{proof}
If $M$ has compact Cauchy hypersurfaces, the two alternatives are those of Corollary~\ref{cor:HP}. So let us suppose that the Cauchy hypersurfaces are non-compact.

Condition (i) cannot hold in this case. Indeed, an achronal set without edge is a topological hypersurface, and its projection to a Cauchy hypersurface $\Sigma$ along the flow of a timelike vector field is injective, hence open by the invariance of domain. If the achronal set were compact and non-empty its projection would be open and compact, so it would coincide with $\Sigma$, which is not compact. If (ii) holds, then $M$ is future timelike geodesically incomplete by Theorem~\ref{thm:penrose}. If (iii) holds, then $M$ is timelike geodesically incomplete by Lemma~\ref{lem:cone}.

It remains to show that the product is excluded in the cases listed. Let $M=\R\times\Sigma$ be a product as in the statement.

\emph{Trapped surfaces.} Suppose that $S$ is as in (ii), and consider the function $t|_S$. Let $(e_i)$ be a local orthonormal frame of $S$, and let $H=\sum_i(\nabla_{e_i}e_i)^\perp$, where $\perp$ denotes the projection to the normal bundle. As $\partial_t$ is parallel, the Hessian of $t$ in $M$ vanishes, thus $\Delta_St=dt(H)$. For each null normal field $k$ we have $g(H,k)=-\sum_ig(e_i,\nabla_{e_i}k)=-\theta_k(S)$, which is positive for both the future null directions normal to $S$. Hence $H$ is timelike and past directed, and $\Delta_St=dt(H)<0$ on $S$. This is impossible, since the integral of $\Delta_St$ over the closed manifold $S$ vanishes.

\emph{Genericity.} The integral curves of $\partial_t$ are complete timelike geodesics, and $R(\cdot,\partial_t)\partial_t=0$ as $\partial_t$ is parallel.

\emph{Reconverging cones.} Suppose that (iii) holds and that $\pi_1(M)=\pi_1(\Sigma)$ is infinite. The universal covering of $M$ is the product $\R\times\widetilde\Sigma$, where $\widetilde\Sigma$ is complete and non-compact. It is globally hyperbolic with Cauchy hypersurfaces diffeomorphic to $\widetilde\Sigma$, it satisfies the TCC, and it is geodesically complete. As the covering is a local isometry, the light cone of a point over $p$ reconverges as that of $p$. This contradicts Lemma~\ref{lem:cone}.
\end{proof}

\begin{remark}
In case (iii) the condition on the fundamental group cannot be omitted. Consider the Einstein static universe $\R\times S^n$, $n\ge2$, where $S^n$ is the unit sphere. For $s=t-t(p)$ the expansion of the future light cone of $p$ is a positive multiple of $(n-1)\cot s$, which is negative for $\pi/2<s<\pi$, so every light cone reconverges, but the spacetime is geodesically complete. Here $\Ric(k,k)>0$ for every non-zero null vector $k$, so not even the null genericity condition helps.
\end{remark}

\begin{remark}
The covering argument gives a statement which does not require the TCC. Suppose that $(M,g)$ is globally hyperbolic of dimension $n+1$, $n\ge2$, that it satisfies \eqref{eq:R}, that $\pi_1(M)$ is infinite and that the future light cone of a point reconverges. Then $(M,g)$ is both future timelike and future null geodesically incomplete, even if its Cauchy hypersurfaces are compact. In fact, the universal covering is globally hyperbolic with non-compact Cauchy hypersurfaces, so Lemma~\ref{lem:cone} applies to it, and an incomplete geodesic of the covering projects to an incomplete geodesic of $M$. Observe, however, that the projection of a maximizing geodesic is not necessarily maximizing.
\end{remark}

\section{Conclusions and outlook}\label{sec:conclusions}

We have proved Bartnik's cosmological splitting conjecture. The proof consists in the study of the future cosmological horizon of a hypothetical counterexample, and it has two main steps. In both of them timelike completeness is exploited through the product $M\times\R$ of the spacetime with a spacelike line.

In the first step we show that every connected component of the horizon containing a null line is smooth and totally geodesic. Under null completeness this would follow from Galloway's null splitting theorem \cite{Galloway00}, but null completeness is not among Bartnik's assumptions. We use instead that, at a strictly trapped patch, the affine length of the null segments of the product is bounded up to the first contact, so their small vertical velocity gives a bound on the time separation in $M$. This leads to a focusing theorem for null fronts in which timelike completeness replaces null completeness.

The result of the first step concerns only the horizon, and by itself it gives neither the splitting of the spacetime nor a contradiction. For this we need a second step, in which we study the spacetime near the horizon. From the marginal cuts of the horizon we obtain a collar of non-positive expansion, and we test it, after a deformation in the product, against the lifts of the calibrated rays of the Cauchy Busemann function, which are complete null geodesics. This gives the contradiction.

Some steps may be of use elsewhere, namely the approximation of null rays by short timelike rays (Proposition~\ref{prop:shortrays}), the focusing theorem under timelike completeness (Theorem~\ref{thm:focus}), the null maximum principle with hypotheses at the Alexandrov points only (Theorem~\ref{thm:mp}), and the null splitting theorem (Theorem~\ref{thm:localsplit}). For singularity theorems, the main outcome is that in globally hyperbolic spacetimes the conclusions of the theorems of Penrose and of Hawking and Penrose can be strengthened from causal to timelike incompleteness (Theorems~\ref{thm:penrose} and~\ref{thm:HP}).

We mention some directions which the present approach suggests.

\paragraph{The null convergence condition.} The classical Penrose theorem \cite{penrose1965gravitational} gives future null incompleteness under the NCC, while Theorem~\ref{thm:penrose} gives timelike incompleteness under the stronger condition \eqref{eq:R}. We conjecture that the NCC is sufficient also for the timelike conclusion.

\begin{conjecture}[Timelike Penrose theorem under NCC]\label{conj:timelike-ncc}
Let $(M,g)$ be a globally hyperbolic spacetime of dimension
$n+1$, $n\ge2$, satisfying the null convergence condition and
admitting a noncompact Cauchy hypersurface. Suppose that $M$
contains a nonempty smooth compact spacelike submanifold $S$
of codimension two without boundary, with $\theta_k(S)<0$ for
every nonzero future null normal $k$. Then $(M,g)$ admits a
future-inextendible timelike ray of finite total proper time.
\end{conjecture}

The causal form of Penrose's theorem
\cite[Thm.~6.23]{MinguzziCausality} already supplies a future
null $S$-ray. We propose the following stronger statement about
the time separation from points in the past of such a ray.

\begin{conjecture}[A causal formulation in the spacelike product]\label{conj:lifted-ncc}
Under the hypotheses of Conjecture~\ref{conj:timelike-ncc},
there exist a future null $S$-ray $\gamma\subset E^+(S)$ and
an interior point $q$ of $\gamma$ such that
\[
 \liminf_{\substack{x\to q\\ x\in I^-(\gamma)}}
       \sup_{y\in\gamma}d(x,y)=0 .
\]
Equivalently, writing $P=I^-(\gamma)$ and
$\widetilde P=I^-_{\tM}(\gamma\times\{0\})$ in the product
$(\tM,\tg)=(M\times\R,g+dz^2)$, there are no neighbourhood $V$
of $q$ and $b>0$ for which
\[
 \widetilde P\cap(V\times(-b,b))=(P\cap V)\times(-b,b).
\]
\end{conjecture}

By Lemma~\ref{lem:raycore}, Conjecture~\ref{conj:lifted-ncc} implies Conjecture~\ref{conj:timelike-ncc}. Indeed, the portion of $\gamma$ after $q$ would be the locally uniform limit, in auxiliary arclength, of future timelike rays in $I^-(\gamma)$ whose total proper times tend to zero. A single pair $(\gamma,q)$ suffices. Under \eqref{eq:R}, Proposition~\ref{prop:shortrays} gives more, namely the full limit at every point of every future null $S$-ray.

It may be useful to explain where our proof fails under the NCC alone. A null vector of the product with non-zero vertical component projects to a timelike vector, so in \eqref{eq:productric} we need information on the timelike Ricci curvature. By Remark~\ref{rem:RNCC} the NCC provides a lower bound, but with a constant which is only locally bounded. The null segments in the proof of Lemma~\ref{lem:frontbound} end at points $y$ which go to infinity along the front, and on them the negative part of the Ricci curvature might grow without control. The estimate for the volume swept by the front, Lemma~\ref{lem:sweep} in Appendix~\ref{app:volume}, remains available under the NCC alone, and it might be of help.

\paragraph{Low regularity.} The alternative proof of the focusing theorem in Appendix~\ref{app:volume} separates three questions. The volume bound for the midpoint sets, Lemma~\ref{lem:midvol}, is an instance of the timelike measure contraction property, and it is therefore available in synthetic settings with timelike Ricci curvature bounds \cite{CavallettiMondino,BraunCalisti,mccann2025survey}. The proof of the escape of midpoints, Lemma~\ref{lem:escape}, uses the geodesic equation, and the estimate for the volume swept by the front uses null Jacobi fields. The extension of these two steps to weak regularity is a separate problem. The Lorentzian splitting theorem is known for metrics of class $C^1$ \cite{Quintetnonsmooth}. The analysis of the horizon in Section~\ref{sec:line} and the stability argument of Section~\ref{sec:deform}, instead, use the smoothness of the metric. A version of the conjecture for metrics of low regularity, as considered in \cite{FloresHerreraSolisBartnik}, would require substitutes for these steps.

\paragraph{Weighted spacetimes.} Splitting theorems hold for spacetimes with a weighted measure under curvature conditions of Bakry--\'Emery type \cite{Quintetnonsmooth,CaponioOhanyanOhta}. For finite synthetic dimension the midpoint estimate has a weighted analog, while the expansions entering Sections~\ref{sec:line}--\ref{sec:bend} should be replaced by their weighted counterparts. It would be interesting to establish the corresponding version of Theorem~\ref{thm:main}.

\paragraph{One-sided completeness.} Past timelike completeness enters the analysis of the horizon $\partial I^+(\lambda)$ in Section~\ref{sec:line} and the argument of Proposition~\ref{prop:collar}. In spacetimes which are only future timelike complete, for instance in those with an initial singularity, the future cosmological horizon is still well defined \cite{MinguzziWall}. It is natural to ask which part of its structure, in particular its smoothness near null lines, survives without past completeness.

\paragraph{Constant mean curvature.} Bartnik's conjecture arose in connection with the existence of constant mean curvature Cauchy hypersurfaces \cite{Bartnik1988remarks}. Under its assumptions the existence now follows from the splitting, as the product slices are totally geodesic. The geometric conditions which ensure such hypersurfaces in timelike incomplete cosmological spacetimes remain to be understood, see \cite{GallowayLingRemarksCMC} and the examples in \cite{ChruscielGallowayPollack,LingOhanyanExamples,OhanyanLingVacuum}.

\paragraph{Rigidity of Hawking--Penrose.} While our resolution of Bartnik's splitting conjecture clarifies the rigidity of the Hawking--Penrose singularity theorem in the cosmological case, more effort is required to understand the rigidity in the other scenarios covered by the theorem, particularly in low causality settings.

\appendix
\section{A second proof of the focusing theorem by volume comparison}\label{app:volume}

In this appendix we give a second proof of Theorem~\ref{thm:focus}, under the stronger assumptions of timelike convergence and timelike geodesic completeness. These are satisfied in the application to Bartnik's conjecture. The proof uses Lemma~\ref{lem:patch}, but it does not use the spacelike product, nor the construction of short timelike rays, so it is an independent check of the focusing theorem.

The idea is the following. Let $K$ be a compact subset of a Cauchy hypersurface whose boundary has strictly negative outward null expansion near a point $p$. A small outward deformation of $K$ near $p$ adds to its chronological future only a region of finite volume (Lemma~\ref{lem:sweep}). If a null generator from $p$ escaped $I^+(K)$, the midpoints of the maximal timelike segments from a small open set to far points of this generator would lie in that region. Under the TCC such midpoint sets have volume bounded from below (Lemma~\ref{lem:midvol}), and under timelike completeness they escape to infinity together with the endpoints of the segments, hence infinitely many of them are disjoint (Lemma~\ref{lem:escape}). This is impossible, so the expansion is non-negative.

We give the two volume estimates separately. The first one uses the TCC, while the estimate for the front uses only null convergence and does not require any completeness.

\subsection{Midpoint sets}

\begin{definition}[Midpoint set]
Let $E,E'\subseteq M$. The set of \emph{(timelike) midpoints} from $E$ to $E'$, denoted $\Mid(E,E')$, is the set of all $y\in M$ for which there are $x\in E$ and $z\in E'$ with
\[
d(x,y)=d(y,z)=\tfrac12\,d(x,z)>0.
\]
We write $\Mid(E,q)=\Mid(E,\{q\})$ and $\Mid(q,E)=\Mid(\{q\},E)$, so that the arguments appear in causal order.
\end{definition}

In a globally hyperbolic spacetime, $y\in\Mid(E,E')$ if and only if $y$ is the proper-time midpoint of a length-maximizing timelike geodesic segment from a point of $E$ to a point of $E'$. Indeed, the concatenation of maximizers from $x$ to $y$ and from $y$ to $z$ has length $d(x,z)$, so it is a maximizer, hence an unbroken timelike geodesic \cite[Ch.~10, Prop.~46]{ONeill}.

The following estimate is an instance of the timelike Brunn--Minkowski
inequality and of the timelike measure contraction property
\cite{CavallettiMondino,BraunRenyi}. See \cite[Cor.~3.9(i)]{BraunCalisti}
for a directly applicable version.
For the reader's convenience we include the short proof in the smooth setting, which only uses the timelike cut locus of a point.

\begin{lemma}[Volume of the midpoint set]\label{lem:midvol}
Let $(M,g)$ be a globally hyperbolic spacetime satisfying the timelike convergence condition. Let $q\in M$ and let $E\subseteq M$ be open with compact closure contained in $I^-(q)$. Then $\Mid(E,q)$ is Borel and
\begin{equation*}
    \vol(\Mid(E,q)) \geq 2^{-(n+1)}\vol(E).
\end{equation*}
The same holds for $\Mid(q,E)$ when $\overline E$ is compact and contained in $I^+(q)$.
\end{lemma}

\begin{proof}
We first show that $\Mid(E,q)$ is Borel. The open set $E$ is the union of countably many compact sets $E_i$. For each $i$, the pairs $(x,y)$ with $x\in E_i$ and $d(x,y)=d(y,q)=\tfrac12d(x,q)$ form a closed subset of the compact set $E_i\times(J^+(E_i)\cap J^-(q))$, by continuity of $d$, and $d(x,q)>0$ on $E_i$. The projection of this subset to the second factor is $\Mid(E_i,q)$, which is therefore compact. So $\Mid(E,q)=\bigcup_i\Mid(E_i,q)$ is a countable union of compact sets.

In the past unit timelike hyperboloid at $q$, write $\xi$ for a direction and $r$ for proper time on $r\mapsto\exp_q(r\xi)$. Let $s(\xi)\in(0,\infty]$ be the timelike cut function, the supremum of the $r$ such that the geodesic is defined on $[0,r]$ and maximizes the time separation there. We use the standard properties of the timelike cut locus in a globally hyperbolic spacetime \cite[Ch.~9]{BeemEhrlichEasley}, in the reversed time orientation. The function $s$ is lower semicontinuous, there are no conjugate points before the cut point, and two distinct maximizing segments cannot reach the same point before the cut point \cite[Prop.~9.33, Thms.~9.12 and 9.15]{BeemEhrlichEasley}. Hence the pre-cut domain $\mathcal A=\{r\xi:0<r<s(\xi)\}$ is open, and $\exp_q$ restricts to a diffeomorphism of $\mathcal A$ onto an open subset of $I^-(q)$. Every $x\in I^-(q)$ is reached from $q$ by a maximizing timelike geodesic, at a parameter not larger than $s(\xi)$. So the complement of $\exp_q(\mathcal A)$ in $I^-(q)$ lies in $\exp_q(\Gamma)$, where $\Gamma$ is the set of vectors $s(\xi)\xi$ in the domain of $\exp_q$. In polar coordinates $\Gamma$ is the graph of the Borel function $s$, restricted to a Borel set, so it is Borel; it meets each ray from the origin at most once, hence it is Lebesgue null by Fubini's theorem. Since $\exp_q$ is locally Lipschitz, $\exp_q(\Gamma)$ has measure zero. Therefore the complement of $\exp_q(\mathcal A)$ in $I^-(q)$, which is relatively closed and hence Borel, is null. Thus the polar coordinates $(r,\xi)$ on $\mathcal A$ parametrize an open subset of full measure in $I^-(q)$; for an explicit statement see also \cite[Thm.~2.1]{Moretti03}.

Write the volume density there as $j(r,\xi)\,dr\,d\sigma(\xi)$, where $d\sigma$ is hyperboloid volume. Along one radial geodesic let $B$ be the logarithmic derivative $A'A^{-1}$ of the orthogonal Jacobi tensor with $A(0)=0$, $A'(0)=\mathrm{Id}$. In a parallel frame, $A(r)v$ is the Jacobi field along the radial geodesic with initial position zero and initial derivative $v\perp\xi$. The endomorphism $B$ acts symmetrically on the $n$-dimensional spacelike normal space. The Jacobi equation gives
\[
(\log j)'=H=\tr B,\qquad H'=-\tr(B^2)-\Ric(\dot\gamma,\dot\gamma)\le -H^2/n.
\]
Consequently $j^{1/n}$ is concave, with value zero at $r=0$ since $A(r)=r\,\mathrm{Id}+O(r^3)$. In particular $j(r/2,\xi)\ge 2^{-n}j(r,\xi)$. This is the density estimate behind the Lorentzian Bishop--Gromov theorem, compare \cite[Thm.~2.3 and Cor.~2.4]{EhrlichSanchez00}. Radial halving is injective and open on the pre-cut domain. Apply it to the polar preimage of $E$ on that domain. Its image in $M$ consists of midpoints and has volume given by integrating $\tfrac12 j(r/2,\xi)\,dr\,d\sigma$. The additional factor $1/2$ is the radial Jacobian. The excluded part of $E$ has zero volume, giving the claim.
\end{proof}

\begin{lemma}[Escape of midpoints]\label{lem:escape}
Let $(M,g)$ be globally hyperbolic and future timelike geodesically complete. Let $E\subseteq M$ be non-empty with compact closure, and let $(q_j)$ be a sequence leaving every compact subset of $M$. Suppose there is a constant $c>0$ such that
\[
d(x,q_j)\ge c \qquad\text{for every }x\in E\text{ and every }j.
\]
Then for every compact $K\subseteq M$ one has $\Mid(E,q_j)\cap K=\emptyset$ for all sufficiently large $j$. In particular, some subsequence of the sets $\Mid(E,q_j)$ is pairwise disjoint. The time-dual statement holds under past timelike geodesic completeness, with $d(q_j,x)$ and $\Mid(q_j,E)$.
\end{lemma}

\begin{proof}
For a convex normal neighbourhood $U$ and $p,r\in U$, write $\log^U_p(r)$ for the initial velocity of the geodesic in $U$ from $p$ to $r$, parametrized on $[0,1]$.

Suppose that a compact set $K$ meets infinitely many of the midpoint sets. Passing to a subsequence, choose $x_j\in E$ and a future-directed unit-speed maximizing geodesic from $x_j$ to $q_j$ whose midpoint $z_j$ lies in $K$. By compactness we may assume that $x_j\to x\in\overline E$ and $z_j\to z\in K$. Since the time separation is continuous,
\[
d(z_j,q_j)=d(x_j,z_j)\longrightarrow d(x,z)=:\ell\ge c/2 .
\]
In particular $x\ll z$. Choose a convex normal neighbourhood $U$ of $z$ and an open neighbourhood $V$ with $z\in V\Subset U$. For all large $j$ we have $z_j\in V$ and $q_j\notin\overline V$. Let $y_j$ be the first point where the segment from $z_j$ to $q_j$ meets $\partial V$. Passing to a further subsequence, $y_j\to y\in\partial V$. Thus $y\ne z$, and $z\le y$ by closedness of the causal relation. Since the geodesic from $x_j$ to $y_j$ maximizes through $z_j$, continuity of the time separation gives
\[
d(x,y)=d(x,z)+d(z,y).
\]
Concatenating maximizing segments from $x$ to $z$ and from $z$ to $y$ therefore gives a maximizer from $x$ to $y$. As $x\ll z$, this maximizer is a timelike geodesic up to reparametrization. In particular $d(z,y)>0$.

The segment from $z_j$ to $y_j$ lies in $\overline V\subset U$ and has length $d(z_j,y_j)$. By smoothness of $\log^U$ and continuity of the time separation, its future unit tangent at $z_j$ satisfies
\[
v_j=\frac{\log^U_{z_j}(y_j)}{d(z_j,y_j)}\longrightarrow v:=\frac{\log^U_z(y)}{d(z,y)}.
\]
The limit $v$ is future unit timelike, and future timelike geodesic completeness ensures that $\exp_z(\ell v)$ is defined. Continuing the same geodesic from $z_j$ for the remaining proper time $d(z_j,q_j)$ gives
\[
q_j=\exp_{z_j}\!\bigl(d(z_j,q_j)\,v_j\bigr)\longrightarrow\exp_z(\ell v),
\]
contrary to the assumption that $(q_j)$ leaves every compact set.

For the last assertion, note that each $\Mid(E,q_j)$ is contained in the compact set $J^+(\overline E)\cap J^-(q_j)$. Put $j_1=1$. If indices $j_1<\dots<j_k$ have been chosen with $\Mid(E,q_{j_1}),\dots,\Mid(E,q_{j_k})$ pairwise disjoint, the set
\[
D_k=\bigcup_{l=1}^kJ^+(\overline E)\cap J^-(q_{j_l})
\]
is compact and contains these midpoint sets. By what we have shown there is $j_{k+1}>j_k$ with $\Mid(E,q_{j_{k+1}})\cap D_k=\emptyset$. This gives the required subsequence.
\end{proof}

\subsection{Volume swept by a deformed front}

\begin{lemma}[Volume swept by a deformed front]\label{lem:sweep}
Let $\Sigma$ be a smooth spacelike Cauchy hypersurface in $(M,g)$, with induced Riemannian metric $h$. Assume $n\ge2$ and the null convergence condition $\Ric(k,k)\ge0$ for null $k$. Let $K \subseteq \Sigma$ be compact, let $C$ be an open smooth boundary patch of $K$ in $\Sigma$, and take $0\le\psi\in C^\infty_c(C)$. Let $K_s$, $0\le s\le1$, be $K$ enlarged outwards on $C$ to the normal graph of $s\varepsilon\psi$, for $\varepsilon>0$ sufficiently small that the $K_s$ form nested sets. Writing $m_s$ for the outward unit normal of the deformed
boundary in $\Sigma$, suppose that
$\theta_{\nu+m_s}\le -c<0$ on the moving part of each
graph, including at $s=0$. Then
\[
\vol\big(I^+(K_1)\setminus I^+(K)\big)\le\frac{n-1}{c}\,\vol_h(K_1\setminus K).
\]
Replacing future by past everywhere gives the past version.
\end{lemma}

\begin{proof}
In an $h$-normal tube about $\operatorname{supp}\psi$, write $T(x,t)=\exp^\Sigma_x(tm(x))$, and $\Phi_s(x)=T(x,s\varepsilon\psi(x))$. The enlargement adjoins $T(x,t)$ for $0\le t\le s\varepsilon\psi(x)$, so every $K_s$ is compact. Write $m_s$ for the new outward unit normal at $\Phi_s(x)$ and $k_s=\nu+m_s$ there. The moving part is the image of $\{\psi>0\}$.

\emph{Covering the region.} Global hyperbolicity gives closedness of $J^+(K)$, and push-up gives $\partial J^+(K)=J^+(K)\setminus I^+(K)$. This achronal boundary has zero spacetime volume, since locally it is a Lipschitz graph. It suffices to cover $y\in I^+(K_1)\setminus J^+(K)$. Set $s_*=\inf\{s:y\in J^+(K_s)\}$. The relation $\le$ is closed, $K_1$ is compact and the nested sets $K_s$ depend continuously on $s$. Thus $y\in J^+(K_{s_*})$ and $s_*>0$. We also have $y\notin I^+(K_{s_*})$. Otherwise a point of $K_{s_*}$ in the open set $I^-(y)$ would be approximable by points in $K_s$, $s<s_*$, as is seen directly from the tube coordinates. A starting point $p\in K_{s_*}$ of a causal segment
to $y$ must lie in $K_{s_*}\setminus K$, since
$y\notin J^+(K)$. By Lemma~\ref{lem:patch}, applied
to $K_{s_*}$, the point $p$ lies on
$\partial_\Sigma K_{s_*}$, hence
$p=\Phi_{s_*}(x)$ for some $x\in C$ with $\psi(x)>0$.
Moreover, the segment is a null geodesic with initial
tangent a positive multiple of $k_{s_*}(x)$. Consequently
\[
y=F(s_*,x,\lambda),\qquad F(s,x,\lambda)=\exp_{\Phi_s(x)}(\lambda k_s(x)),\qquad \psi(x)>0
\]
for some $\lambda>0$. By Lemma~\ref{lem:patch}, this segment has no focal point to the deformed boundary for parameters in $(0,\lambda)$.

\emph{Range and Jacobian.} Fix $(s,x)$ and put $k=\partial_\lambda F$. Along its null geodesic, the quotient $k^\perp/\R k$ is a Euclidean space of dimension $N=n-1$, called the screen. Varying $x$ produces Jacobi fields orthogonal to $k$: their scalar products with $k$ vanish initially and are constant since the variation is through affinely parametrized null geodesics. Their projections define the screen Jacobi map from the initial tangent space of the deformed boundary. Denote its absolute determinant by $a(\lambda)$, normalized by $a(0)=1$. Loss of rank of this map is precisely a focal point. Before its first zero, the logarithmic derivative $B$ of the screen Jacobi map is symmetric (the null normals issue orthogonally from the patch), and the null Raychaudhuri equation \cite[Eq.~(6.13)]{MinguzziCausality} gives
\[
(\log a)'=\theta,\qquad \theta'=-\tr(B^2)-\Ric(k,k)\le-\theta^2/N.
\]
Thus $a^{1/N}$ is concave and has initial derivative $\theta(0)/N\le -c/N$. Consequently for a segment reaching $y$ we have $\lambda\le N/c$ and $a(\lambda)\le1$, also when its endpoint is focal. These bounds concern the parameters where the exponential exists.

Let $J_s(x)$ be the area Jacobian of $\Phi_s$ from the original patch to the deformed one. With respect to $ds\,dA_h(x)\,d\lambda$ the absolute spacetime Jacobian of $F$ is
\[
|\Jac F|=|g(\partial_sF,k)|\,a(\lambda)J_s(x)=|h(\partial_s\Phi_s,m_s)|\,a(\lambda)J_s(x).
\]
Indeed the determinant in a null frame factors into the component paired with $k$ and the screen determinant of the $x$-variations. The identity extends across a rank loss, where both sides vanish. Moreover $\partial_\lambda g(\partial_sF,k)=g(\nabla_sk,k)=\tfrac12\partial_sg(k,k)=0$, and $\partial_s\Phi_s$ is tangent to $\Sigma$.

Apply the area formula \cite[3.2.3]{Federer69} in charts on the Borel subset of the domain where $\psi>0$, $0\le s\le1$, $0\le\lambda\le N/c$ and $a(\lambda)\le1$. It contains a preimage of every $y$ considered above. Multiple coverage can only increase the integral of the absolute Jacobian. We obtain
\[
\vol\big(I^+(K_1)\setminus I^+(K)\big)\le\frac Nc\int_0^1\!\!\int_{\{\psi>0\}}|h(\partial_s\Phi_s,m_s)|\,J_s\,dA_h\,ds<\infty.
\]
In fact the double integral is exactly $\vol_h(K_1\setminus K)$: on $0<s<1$ and $\psi>0$, $(s,x)\mapsto\Phi_s(x)$ parametrizes the added layer once, with the indicated $h$-volume density. Thus the estimate bounds the volume swept out in spacetime by $N/c$ times the volume added on the initial slice. It still holds when some outward null geodesics end at finite affine parameter.
\end{proof}

\begin{remark}
Lemma~\ref{lem:sweep} also holds for closed noncompact $K$.
Choose a compact subset $A\subseteq K$ agreeing with $K$ near
$\operatorname{supp}\psi$. For $D=K_1\setminus K$ we have
\[
 I^+(K_1)\setminus I^+(K)
 \subseteq I^+(A\cup D)\setminus I^+(A).
\]
The added layer on the slice is the same in both estimates.
\end{remark}

\subsection{The contradiction under timelike completeness}

We can now give the second proof. We assume that the TCC holds and that $M$ is future, respectively past, timelike geodesically complete.

\begin{proof}[Second proof of Theorem~\ref{thm:focus}]
We prove the first assertion. Let $\gamma:[0,b)\to M$
be a future-inextendible null geodesic with $\gamma(0)=p$
avoiding $I^+(K)$. If the expansion were negative at $p$, choose a smaller patch with expansion at most $-2c<0$, and an outward bump $\psi$ there with $\psi(p)>0$. Uniform $C^2$ convergence of the normal graphs to the original patch as $\varepsilon\downarrow0$ gives the bound $-c$ on the entire moving part for $0\le s\le1$. Timelike convergence extends to null vectors by continuity. Lemma~\ref{lem:sweep} therefore gives finite volume to $\Omega=I^+(K_1)\setminus I^+(K)$.

The starting point $p$ is interior to $K_1$ in $\Sigma$.
Fix $t_0\in(0,b)$ and put $w=\gamma(t_0)$. Choose a sequence $t_j\nearrow b$
with $t_j>t_0$ and set $q_j=\gamma(t_j)$.
By global hyperbolicity, $(q_j)$ eventually leaves
every compact subset of $M$.
By Lemma~\ref{lem:patch} applied to $K_1$ and $x=p$,
we have $w\in I^+(K_1)$. Take $e_0\in K_1$ with
$e_0\ll w$, and a nonempty open set $E$ with compact
closure in $I^+(e_0)\cap I^-(w)$. Then
$\overline E\subseteq I^-(q_j)$ for every $j$ and
\begin{equation*}
d(e,q_j)\ge d(e,w)\ge\min_{\overline E}d(\cdot,w)>0
\qquad\text{for all }e\in E,\ j\in\N.
\end{equation*}
If $z$ is any midpoint between $e$ and $q_j$, then $e_0\ll e\ll z\ll q_j$. Thus $z\in I^+(K_1)$, and $z\in I^+(K)$ would give $q_j\in I^+(K)$, contrary to avoidance. Thus $\Mid(E,q_j)\subseteq\Omega$ for every $j$.
By Lemma~\ref{lem:escape}, passing to a subsequence if
necessary, we may assume that the sets $\Mid(E,q_j)$ are
pairwise disjoint. Thus
Lemma~\ref{lem:midvol} gives
\[
\vol(\Omega)
\ge \sum_{j=1}^\infty\vol\bigl(\Mid(E,q_j)\bigr)
\ge \sum_{j=1}^\infty 2^{-(n+1)}\vol(E)
=\infty,
\]
contradicting the finiteness of $\vol(\Omega)$.

Time reversal replaces the future outward normal by $-\nu-m_{\rm in}$. Linearity of expansion in the null normal yields the sign in the second assertion.
\end{proof}

\section*{Conflict of interest statement}

The authors confirm that there is no conflict of interest associated with this work.

\section*{Data availability statement}

The authors confirm that there is no data associated with this work.

\section*{Use of AI declaration}

The proofs of the main results were obtained by discussions with LLMs from Anthropic (Claude Opus 5.5 and 5.6) and OpenAI (GPT-6.2 and 6.3 Astra). The arguments of the AI tools were subsequently refined, rewritten and checked in detail by the authors, who take full responsibility for the contents of this work.

\section*{Acknowledgments}

The authors would like to thank Christian Lange for his comments on this manuscript.

This work was supported in part by a grant of access to OpenAI models through the ChatGPT for Academic Researchers program.

This research was funded in part by the Austrian Science Fund (FWF) [Grants DOI 10.55776/EFP6, 10.55776/STA32 and 10.55776/J4913]. For open access purposes, the authors have applied a CC BY public copyright license to any author accepted manuscript version arising from this submission.

\bibliography{references}
\bibliographystyle{abbrv}

\end{document}